\documentclass[preprint,11pt]{elsarticle}
\biboptions{numbers,sort}

\usepackage[T1]{fontenc}
\usepackage[utf8]{inputenc}
\usepackage{amsmath,amssymb,amsthm}
\usepackage[lmargin=2.5cm,tmargin=2.5cm,bmargin=2.5cm,rmargin=2.5cm]{geometry}
\usepackage{graphicx,float,placeins}
\usepackage{subcaption}
\graphicspath{{figuras/}}
\usepackage{indentfirst}
\usepackage{xcolor}
\usepackage{hyperref}
\hypersetup{
  colorlinks=true,linkcolor=blue,citecolor=blue,urlcolor=blue,
  pdftitle={Attracting crossing tori via Neimark\textendash Sacker bifurcation in equivariant 3D Filippov systems with a visible\textendash visible two-fold},
  pdfauthor={Samuel Carlos S. Ferreira}
}
\newtheorem{theorem}{Theorem}
\newtheorem{proposition}{Proposition}
\newtheorem{lemma}{Lemma}
\theoremstyle{definition}
\newtheorem{definition}{Definition}
\newtheorem{remark}{Remark}

\DeclareMathOperator{\tr}{tr}
\DeclareMathOperator{\Fix}{Fix}
\newcommand{\CL}{\mathfrak{X}_{\text{\scriptsize$L$}}}
\newcommand{\CLtf}{\mathfrak{X}_{\text{\scriptsize T}}}
\newcommand{\CLequi}{\mathfrak{X}_{\text{\scriptsize S}}}
\newcommand{\R}{\mathbb R}
\newcommand{\T}{\mathbb T}
\newcommand{\dd}{\,\mathrm d}

\begin{document}

\begin{frontmatter}

\title{Attracting crossing tori via Neimark--Sacker bifurcation in equivariant 3D Filippov systems with a visible--visible two-fold}

\author[unifei]{Samuel Carlos S. Ferreira\corref{cor1}}
\ead{ferreira.samuelcarlos@gmail.com}
\cortext[cor1]{Corresponding author.}
\affiliation[unifei]{organization={Instituto de Ciências Puras e Aplicadas, Universidade Federal de Itajubá, Campus Itabira}, postcode={35903-087}, city={Itabira}, state={MG}, country={Brazil}}

\begin{abstract}
A symmetric periodic orbit of a three-dimensional Filippov system can lose stability to an attracting torus whose trajectories cross the switching plane at every contact. This bifurcation is studied in equivariant piecewise-affine systems with a visible--visible two-fold, whose normal form separates the eigenvalues and focal-plane inclination governing crossing returns from a piecewise shear that deforms the flights. A single flight followed by the symmetry defines a reduced map whose square gives the full return. Flight time parametrizes the branch of symmetric orbits with two crossings per period and, when focal expansion dominates transverse contraction, the surface on which the derivative of the reduced map has unit determinant. Three expansion thresholds locate the strong resonances of the reduced map. Strict log-concavity of the determinant in flight time and a flight recurrence yield a negative first Lyapunov coefficient across the nonresonant region, making the Neimark--Sacker bifurcation supercritical. Flights from the attracting invariant curve and its symmetric image form two differentiable annuli joining on the switching plane into a symmetric attracting topological torus around the repelling cycle. For every shear, these annuli meet with a corner along an open arc of each intersection curve.
\end{abstract}

\end{frontmatter}

\section{Introduction}\label{sec:intro}

In piecewise-smooth dynamical systems, the interaction between vector fields across a switching surface can generate complex dynamics even when the fields are affine. In Filippov systems, trajectories may cross the surface or slide along it~\cite{Filippov1988,diBernardo2008}. Such dynamics arise in relay control, mechanical systems with dry friction, and neuronal and electronic systems with thresholds~\cite{Brogliato,belykh,coombes2023,MakarenkovLamb2012}.

Transitions between crossing and sliding are organized by tangencies to the switching surface. A quadratic tangency is called a fold, which is visible when the tangent trajectory locally lies on the side where its field acts, and invisible otherwise. In three dimensions, two fold curves may intersect transversally at a two-fold singularity~\cite{ColomboJeffrey2013,ColomboJeffrey2011,JeffreyColombo2009,Teixeira1990}. At a visible--visible two-fold, both tangent trajectories curve away from the switching surface, so a crossing return must extend beyond a neighborhood of the singularity~\cite{ColomboJeffrey2013}. Half-return maps have been used to establish the existence of large-amplitude limit cycles in three-dimensional piecewise-affine systems with concurrent tangency lines~\cite{FerreiraFreitasMedrado2026}.

For a smooth vector field in three dimensions, a supercritical Neimark--Sacker bifurcation of a return map generates an attracting invariant torus~\cite{Kuznetsov2023}. In Filippov systems, grazing, sliding and boundary Hopf bifurcations can produce chaotic attractors, invariant polygons, phase locking or grazing of emerging cycles~\cite{diBernardoKowalczykNordmark2002,GlendinningKowalczykNordmark2012,JeffreyHogan2011,NovaesPonceVarao2017,SzalaiOsinga2008,SzalaiOsinga2009}.

Near an invisible--invisible two-fold, Castillo~\cite{Castillo2020} found numerical evidence of an invariant torus in a pseudo-Hopf unfolding. Global connections between invariant cones of such two-folds can yield piecewise-smooth pinched tori and chaotic chains~\cite{GomideTeixeira2022}. For a periodically forced oscillator with dry friction, Zhang et al.~\cite{ZhangZengLiXieGrebogi2021} proved the existence of a forward-invariant torus. Analytical results on isolated tori in autonomous three-dimensional piecewise-affine systems remain scarce. In recent work, C\^andido, Novaes and Rivera~\cite{CandidoNovaesRivera2026} established attracting and repelling isolated tori in a piecewise-linear family using a perturbative criterion for Neimark--Sacker bifurcations of near-identity maps.

This article continues the dynamical study of the class of three-dimensional piecewise-affine Filippov systems with a visible--visible two-fold introduced in~\cite{FerreiraGlobal2026}. These systems are equivariant under the involution $S(x,y,z)=(-y,-x,-z)$. Because every point of each fold line is visible, the planar motion that determines flight time decouples from the transverse coordinate. For each field the flight time thus depends only on the normal velocity at departure. The traces of the invariant focal planes on the switching plane, called \emph{focal lines}, pass through the two-fold and are exchanged by $S$, so a single inclination determines both.

A common affine change of coordinates and a positive time rescaling give the normal form $Z_\kappa$ with switching plane $\Sigma=\{z=0\}$ and eigenvalues $\lambda,\mu\pm i$. The fold lines are the coordinate axes on $\Sigma$, and the focal lines $x=Hy$ and $y=Hx$ are distinct and lie in the crossing region away from the origin. The eigenvalues and the inclination $H>0$ determine the crossing half-returns and flight times. The shear parameter $\kappa\in\R$ changes the shape of the flights while preserving their endpoints and durations.

In the regime $\lambda<-\mu<0$, where transverse contraction dominates focal expansion, the dynamics for positive inclinations below the infinite-amplitude threshold is described in~\cite{FerreiraGlobal2026}. For $\kappa\le-(\lambda+2\mu)$, the unique periodic orbit of the selected dynamics is symmetric, orbitally asymptotically stable and almost-globally attracting. As the inclination increases, the cycle passes from two flights and two sliding segments through grazing to a crossing cycle with two crossings per period. Under the same shear condition, trajectories starting at crossings, in the sliding region or at regular exit folds either converge orbitally to the cycle or reach the two-fold in finite time. Above the shear threshold, trajectories from a nonempty open set escape to infinity, while in the crossing regime the cycle remains hyperbolic and orbitally asymptotically stable for every $\kappa$.

The present study follows the same branch into the regime $-\mu<\lambda<0$, where focal expansion dominates transverse contraction. Changing the inclination still moves the crossing points and changes the time spent in each half-space. Can this change alone destabilize the symmetric cycle and generate an attracting crossing torus? For the reduced return, the supercritical Neimark--Sacker mechanism considered here requires a transversal passage of the multipliers through the unit circle away from strong resonances and a negative first Lyapunov coefficient~\cite{Kuznetsov2023}. To obtain a torus, the nearby flights must also return to the crossing region.

Computing the first Lyapunov coefficient directly would require differentiating a return map whose flight time solves a transcendental equation. The key observation is that the same area change that detects the loss of stability also determines the direction of the bifurcation. The log Jacobian of the reduced map depends only on flight time. Near the critical cycle, variations in duration lower its angular mean in two ways. The log Jacobian is strictly concave, and the recurrence for successive flights shifts the mean duration towards longer flights, where the log Jacobian is smaller. Together these effects give a negative first Lyapunov coefficient wherever the critical eigenvalues are nonreal and free of strong resonances.

Since the shear preserves the crossing returns, the dynamics of crossing trajectories for $\lambda<0<\mu$ and $H\in(0,1)\cup(1,\infty)$ can be studied in the canonical representative $Z=Z_0=(X,Y)$, whose upper field is
\begin{equation}\label{eq:family}
X(x,y,z)=\Bigl(\lambda x-H\bigl((\lambda-\mu)^2+1\bigr)z+H,\; 2\mu y-(1+\mu^2)z+1,\; y\Bigr),\qquad z>0,
\end{equation}
and $Y=S\circ X\circ S$ for $z<0$, with the Filippov convention on $\Sigma$. The symmetric crossing branch lies inside $\mathcal P=\{(\lambda,\mu,H)\mid \lambda<0<\mu,\ 0<H<1\}$.

The autonomous $(y,z)$-subsystem has focus $(0,\zeta_\mu)$, where $\zeta_\mu=(1+\mu^2)^{-1}$, so the flight time parametrizes the crossing branch. Let $\Pi_X$ take an initial point on $\Sigma$ to its first return under $X$ and set $F_H=S\circ\Pi_X$, written $F$ when $H$ is understood. The crossing region is $\Sigma^{\mathrm{c}}=\Sigma^{\mathrm{c}}_+\cup\Sigma^{\mathrm{c}}_-$, where $\Sigma^{\mathrm{c}}_+=\{x>0,\ y>0\}\subset\Sigma$ and $\Sigma^{\mathrm{c}}_-=S(\Sigma^{\mathrm{c}}_+)$. Starting at an upward crossing, $F^2$ gives the Poincar\'e map whenever two successive flights end at crossings. A symmetric crossing orbit of \emph{simple period} meets $\Sigma$ twice per period. Its upward crossing is a fixed point of $F$ in $\Sigma^{\mathrm{c}}_+$.

For a half-period $t$, the candidate crossing point $p_0(t)=(x_0(t),y_0(t),0)$ is determined by the return to $S(p_0(t))$. The coordinates, defined for $t\in(\pi,2\pi)$, are
\begin{equation}\label{eq:xy0}
x_0(t)=\zeta_\mu\Bigl(\mu-\frac{e^{\mu t}-\cos t}{\sin t}\Bigr),\qquad
y_0(t)=\zeta_\mu\Bigl(\frac{\cos t-e^{-\mu t}}{\sin t}-\mu\Bigr).
\end{equation}
Let $\tau_{\mathrm g}$ denote the unique zero of $y_0$ in $(\pi,2\pi)$, called the \emph{grazing time}. The dependence of these functions on $\mu$ is understood.

The interval $\pi<t<\tau_{\mathrm g}$ corresponds to positive departure ordinates. To track the loss of stability along the symmetric crossing branch of~\cite{FerreiraGlobal2026}, the first theorem recalls its existence interval and describes how the Jacobian determinant of the reduced map varies along the branch.

\begin{theorem}[The symmetric crossing branch of simple period]\label{thm:crossing}
Let $\lambda<0<\mu$. The limiting inclinations at grazing and infinite amplitude are $H_{\mathrm g}=e^{\lambda\tau_{\mathrm g}}$ and $H_\infty=(1+e^{(\lambda+\mu)\pi})/(e^{\mu\pi}+e^{\lambda\pi})$, respectively. For $t\in(\pi,\tau_{\mathrm g})$, define the closing inclination
\begin{equation}\label{eq:xyeta}
\eta(t)=\frac{y_0(t)+e^{\lambda t}x_0(t)}{x_0(t)+e^{\lambda t}y_0(t)}.
\end{equation}
The function $\eta$ is a strictly decreasing bijection from $(\pi,\tau_{\mathrm g})$ onto $(H_{\mathrm g},H_\infty)$. The system $Z$ has a unique symmetric crossing orbit of simple period for $H_{\mathrm g}<H<H_\infty$ and none outside this interval. Its period is $2t$ and its contacts are $p_0(t)$ and $S(p_0(t))$, where $t=\eta^{-1}(H)$.

Along this branch, $N(t)=DF_{\eta(t)}(p_0(t))$ has determinant $\det N=e^{(\lambda+2\mu)t}y_0(t)/x_0(t)$, continuous and strictly increasing in $H$ from $0$ to $e^{(\lambda+\mu)\pi}$.
\end{theorem}

Write $\gamma_H$ for this orbit, $\gamma_{(\lambda,\mu,H)}$ when the eigenvalues vary, and $p^*=p_0(\eta^{-1}(H))$ for its upward crossing. As $H$ increases, the flights shorten and the local area factor $\det N$ increases. It reaches one if and only if $-\mu<\lambda<0$. Denote the corresponding half-period by $t_D(\lambda,\mu)$ and the inclination by $H_D(\lambda,\mu)=\eta(t_D(\lambda,\mu))$. The graph of $H_D$ is the bifurcation surface.

The area factor alone leaves the nature of the eigenvalues undetermined. On this surface $|\tr N|<2$ gives a nonreal pair, and the trace determines the rotation angle. The values $0,-1,-2$ correspond to the $1\!:\!4$, $1\!:\!3$ and $1\!:\!2$ resonances of $F$, respectively. For a fixed expansion rate $\mu$, which of these values can the trace reach as $\lambda$ varies?

\begin{theorem}[Strong-resonance thresholds and analytic resonance curves]\label{thm:thresholds}
For each $\mu>0$, the trace $\tr N(t_D(\lambda,\mu))$ attains a minimum $m_{\mathrm{tr}}(\mu)$ over $-\mu<\lambda<0$. There exist $1/2<\mu_0<\mu_1<\mu_2<3/2$ such that for $j=0,1,2$,
\[
 m_{\mathrm{tr}}(\mu)>-j\iff\mu<\mu_j,\qquad
 m_{\mathrm{tr}}(\mu)=-j\iff\mu=\mu_j.
\]
For $\mu>\mu_j$, the trace is below $-j$ on a nonempty open subset of the slice.
Each level $\tr N=-j$ defines a connected real-analytic curve in the $(\lambda,\mu)$-plane.
\end{theorem}

Thus for $0<\mu<\mu_0$ the entire slice avoids strong resonances. For larger $\mu$ the trace selects the admissible part of the slice. Set
\begin{equation}\label{eq:R_intro}
\mathcal R=\{(\lambda,\mu)\mid \mu>0,\ -\mu<\lambda<0,\ \tr N\in(-2,2)\setminus\{-1,0\}\ \text{at }t_D(\lambda,\mu)\}.
\end{equation}
On $\mathcal R$ the eigenvalues of the reduced map $F$ are nonreal and free of strong resonances. Squaring its eigenvalues can introduce additional resonances in the full return $F^2$, but the corresponding resonant terms vanish at $\tr N=1$ and $\tr N=\pm\sqrt{2}$. The linearization determines the angle of rotation. Whether nearby points move towards an emerging invariant curve depends on the first Lyapunov coefficient. A further question is whether the flights from that curve join to form a torus.

\begin{theorem}[Supercritical Neimark--Sacker bifurcation and attracting invariant torus]\label{thm:main}
Let $(\lambda,\mu)\in\mathcal R$. As $H$ increases through $H_D(\lambda,\mu)$, both $\det N$ and the product $(\det N)^2$ of the nontrivial Floquet multipliers cross one transversally. The fixed point $p^*$ of $F$ undergoes a supercritical Neimark--Sacker bifurcation. For some $H_D^+\in(H_D,H_\infty)$ and every $H\in(H_D,H_D^+)$, the following hold.
\begin{enumerate}
\item The cycle $\gamma_H$ is hyperbolic and repelling. An $F$-invariant Jordan curve $\mathcal K_H\subset\Sigma^{\mathrm{c}}_+$ bounds a closed disk containing $p^*$ in its interior and satisfies $\max_{a\in\mathcal K_H}\|a-p_0(t_D)\|\to0$ as $H\downarrow H_D$.
\item The set $\mathcal K_H\cup\{p^*\}$ has a positively invariant neighborhood $U_H\subset\Sigma^{\mathrm{c}}_+$ under $F$. Every orbit from $U_H\setminus\{p^*\}$ has its $\omega$-limit set in $\mathcal K_H$, and each of its $X$-flights ends in $\Sigma^{\mathrm{c}}_-$.
\item The $X$-flights from $\mathcal K_H$ and the $Y$-flights from $S(\mathcal K_H)$ form a compact invariant topological torus $\T_H$ with $\T_H\cap\Sigma=\mathcal K_H\cup S(\mathcal K_H)\subset\Sigma^{\mathrm{c}}$. The torus is symmetric and $S$ acts freely on $\T_H$, sending the trajectory through $a\in\mathcal K_H$ to that through $F^{-1}(a)$.

The cycle $\gamma_H$ lies in a bounded component of $\R^3\setminus\T_H$. All forward trajectories starting sufficiently close to $\T_H\cup\gamma_H$, except those on $\gamma_H$, meet $\Sigma$ only at crossings, approach $\T_H$ and have their $\omega$-limit sets in $\T_H$.
\end{enumerate}
\end{theorem}

Attraction to $\T_H$ leaves open how much of it a single trajectory visits. The return to $\mathcal K_H$ distinguishes periodic motion from dense motion. The regularity of the torus poses a separate question. Each family of flights forms a $C^2$ annulus up to $\Sigma$, yet for every shear $\kappa\in\R$ the annuli meet with a corner along an open arc of each crossing curve.

Sections~\ref{sec:prelim} and~\ref{sec:dvf} describe the switching geometry and the normal form of the equivariant class. The recurrence for successive crossings in Section~\ref{sec:model} and the resonance thresholds in Section~\ref{sec:surface} lead to the sign calculation in Section~\ref{sec:lyapunov}, where the first Lyapunov coefficient is obtained from the logarithm of the Jacobian. Section~\ref{sec:torus} joins the flights into a torus, describes its dynamics and regularity, and carries the results back to the original class. A numerical illustration in Subsection~\ref{subsec:numerics} precedes the concluding remarks in Section~\ref{sec:conclusion}.

\section{Preliminaries}\label{sec:prelim}

To construct a torus from a curve on the switching plane, each flight must admit a unique continuation at both endpoints. This holds at crossings, where the normal components of the two fields have the same nonzero sign. The notation for the switching regions follows~\cite{Filippov1988,diBernardo2008}.

\subsection{Filippov vector fields and tangencies}\label{subsec:filippov_geometry}

Let $\mathfrak X$ be the set of affine vector fields on $\R^3$, with $X=(X_1,X_2,X_3)\in\mathfrak X$ given by $X_j(x,y,z)=A_jx+B_jy+C_jz+D_j$, $j=1,2,3$, for real coefficients.

\begin{definition}\label{def:cl2z}
Let $\CL$ be the class of piecewise-affine vector fields $Z=(X,Y)$, where $X,Y\in\mathfrak X$ and the matrices $DX$ and $DY$ each have a nonzero real eigenvalue and a nonreal conjugate pair. Let $f(x,y,z)=z$, $\Sigma=f^{-1}(0)$ and $\Sigma^\pm=\{\pm z>0\}$. The vector field off the switching plane is given by
\[
 Z(p)=\begin{cases}
 X(p),&p\in\Sigma^+,\\
 Y(p),&p\in\Sigma^-.
 \end{cases}
\]
\end{definition}

To decide how the two flows can be joined on the switching plane, consider the Lie derivatives $Xf(p)=\langle X(p),\nabla f(p)\rangle$ and $Yf(p)=\langle Y(p),\nabla f(p)\rangle$, which give the normal components on $\Sigma$. Their signs distinguish passage through the plane from attraction towards or repulsion away from it on both sides.

\begin{definition}\label{def:switching_regions}
For $Z=(X,Y)\in\CL$, define
\[
 \Sigma^{\mathrm{c}}=\{p\in\Sigma\mid Xf(p)Yf(p)>0\},
\]
\[
 \Sigma^{\mathrm{s}}=\{p\in\Sigma\mid Xf(p)<0<Yf(p)\},\qquad
 \Sigma^{\mathrm{e}}=\{p\in\Sigma\mid Yf(p)<0<Xf(p)\}.
\]
These are called the \emph{crossing}, \emph{attracting sliding} and \emph{escaping} regions, respectively.
\end{definition}

At a tangency, at least one of $Xf$ and $Yf$ vanishes. Both Lie derivatives are assumed nonconstant on $\Sigma$, so their zero sets form the tangency lines $L_X$ and $L_Y$. For $U\in\{X,Y\}$, the second Lie derivative $U^2f=U(Uf)$ determines the local curvature at a quadratic contact.

\begin{definition}\label{def:fold}
A point $p\in L_X$ ($q\in L_Y$) is a \emph{fold}, or quadratic tangency, if $X^2f(p)\ne0$ ($Y^2f(q)\ne0$). A fold of $X$ is visible if $X^2f(p)>0$ and invisible if $X^2f(p)<0$. A fold of $Y$ is visible if $Y^2f(q)<0$ and invisible if $Y^2f(q)>0$. A point at a transverse intersection of $L_X$ and $L_Y$ is a \emph{two-fold} if it is a fold of both fields, and is a visible--visible two-fold if both folds are visible.
\end{definition}

Writing the third component of $Y$ as $a_3x+b_3y+c_3z+d_3$, the tangency lines are
\[
 \begin{aligned}
 L_X&=\{(x,y,z)\in\Sigma\mid A_3x+B_3y+D_3=0\},\\
 L_Y&=\{(x,y,z)\in\Sigma\mid a_3x+b_3y+d_3=0\}.
 \end{aligned}
\]
Here nonconstancy means $A_3^2+B_3^2\ne0$ and $a_3^2+b_3^2\ne0$, and $\Sigma$ is identified with $\R^2$ via $(x,y,0)\leftrightarrow(x,y)$.

At a visible fold the tangent trajectory lies locally in the half-space of the corresponding field, whereas at an invisible fold it lies in the opposite half-space~\cite{ColomboJeffrey2013}. At a visible--visible two-fold both tangent trajectories locally bend into their own half-spaces, giving rise to the question of returns away from the tangency.

\subsection{Selected crossing trajectories and periodic orbits}\label{subsec:filippov_setting}

Because $X\in\mathfrak X$ is affine, the differential equation $\dot{\mathbf x}(t)=X(\mathbf x(t))$ generates a global flow $\varphi_X(t,p_0)$ through $p_0\in\R^3$, with $\varphi_X(0,p_0)=p_0$ and
\[
 \frac{\partial}{\partial t}\varphi_X(t,p_0)=X(\varphi_X(t,p_0)).
\]
The lower flow $\varphi_Y$ is defined analogously.

The selected trajectory $\varphi_Z(t,p_0)$ follows $X$ in $\Sigma^+$ and $Y$ in $\Sigma^-$ and switches fields at crossings. At points with $Xf(p)>0$ and $Yf(p)>0$, the incoming $Y$-arc joins the outgoing $X$-arc, with the reverse order for negative normal components. This continuation is unique in both time directions. The trajectory is considered for as long as all its contacts with $\Sigma$ are crossings. The $X$-flight from a visible fold determines an endpoint of the flight-time interval.

A \emph{flight} is an arc of $X$ or $Y$ between successive contacts with $\Sigma$ or from an initial point off $\Sigma$ to its first contact. Its interior lies in $\Sigma^+$ for an $X$-flight and in $\Sigma^-$ for a $Y$-flight.

\begin{definition}\label{def:orbit}
Let $p_0\in\Sigma^+\cup\Sigma^-\cup\Sigma^{\mathrm{c}}$, and let $I_{p_0}\ni0$ be the maximal open time interval on which the selected crossing trajectory stays in $\Sigma^+\cup\Sigma^-\cup\Sigma^{\mathrm{c}}$.
\begin{itemize}
 \item The \emph{orbit} through $p_0$ is
 \[
  \gamma(p_0)=\{\varphi_Z(t,p_0)\mid t\in I_{p_0}\}.
 \]
 \item A nonconstant orbit $\gamma(p_0)$ is \emph{periodic} if $I_{p_0}=\R$ and there exists $T>0$ such that
 \[
  \varphi_Z(t+T,p_0)=\varphi_Z(t,p_0)
 \]
 for every $t\in\R$. The least such $T$ is called its \emph{period}.
\end{itemize}
\end{definition}

A trajectory can cross $\Sigma$ many times before closing. The branch studied here closes after the smallest possible number of transverse crossings.

\begin{definition}\label{def:simple_period}
Let $\gamma$ be a periodic orbit of $Z$.
\begin{itemize}
 \item The orbit $\gamma$ is a \emph{crossing periodic orbit} if
 \[
  \varnothing\ne\gamma\cap\Sigma\subset\Sigma^{\mathrm{c}}.
 \]
 \item A crossing periodic orbit $\gamma$ has \emph{simple period} if
 \[
  \gamma\cap\Sigma=\{p_0,p_1\},\qquad p_0\ne p_1.
 \]
 \item The orbit $\gamma$ is a \emph{limit cycle} if it is isolated among the periodic orbits of $Z$.
\end{itemize}
\end{definition}

An orbit of simple period closes after two half-returns. Orbital stability means that trajectories starting close to a periodic orbit $\gamma$ exist for all forward time and stay arbitrarily close to it, while orbital asymptotic stability requires in addition that $\operatorname{dist}(\varphi_Z(t,p),\gamma)\to0$ as $t\to+\infty$ for every $p$ sufficiently close to $\gamma$. For a trajectory defined for all $t\ge0$, the $\omega$-limit set of $p_0$ consists of the limits of $\varphi_Z(t_n,p_0)$ along sequences $t_n\to+\infty$.

\section{An equivariant class of Filippov systems}\label{sec:dvf}

The flight time along a symmetric cycle depends on where the cycle crosses the switching plane. In the equivariant class considered here, the inclination of the focal planes provides a parameter for moving these crossings. Symmetry allows a single half-return to describe both flights. This class, its normal form and the symmetric crossing branch were introduced in~\cite{FerreiraGlobal2026}.

\subsection{Geometric class and equivariance}\label{subsec:geometric_equivariance}

Each affine field in $\CL$ has a unique equilibrium (zero of the field), since its linear part is invertible. Let $W^X$ and $W^Y$ be the invariant affine planes through the respective equilibria associated with the complex conjugate eigenvalues, with traces $r^X=W^X\cap\Sigma$ and $r^Y=W^Y\cap\Sigma$. These are the focal planes and focal lines, respectively.

The geometry of the fold lines determines which data are needed to predict the next contact. Since $X$ is affine, its normal acceleration $X^2f$ is affine along $L_X$. Positivity on the entire line forces this acceleration to be constant there. In coordinates given by the normal velocities and the height above $\Sigma$, the height and its derivative then evolve independently of the transverse coordinate. The same argument applies to $Y$ with the opposite sign.

\begin{definition}\label{def:CLperp}
Let $\CLtf\subset\CL$ denote the class of systems $Z=(X,Y)$ for which every point of $L_X$ and $L_Y$ is a visible fold for the corresponding vector field. The four lines $L_X,L_Y,r^X,r^Y$ are pairwise distinct and concurrent at a visible--visible two-fold $p_{\mathrm{tf}}$, with $(r^X\cup r^Y)\setminus\{p_{\mathrm{tf}}\}\subset\Sigma^{\mathrm{c}}$.
\end{definition}

Taking the two-fold as the origin removes the constant terms from the equations of both focal lines. Their position in $\Sigma^{\mathrm{c}}$ ensures that a flight in a focal plane meets $\Sigma$ at a crossing whenever it returns away from the two-fold. When the real eigenvalue is negative, a flight returning to the plane ends closer to the corresponding focal line than it began, unless it lies in the focal plane. The symmetry below relates the two focal lines and leaves only one inclination to specify.

\begin{definition}\label{def:equiva}
Within this geometric class, let $\CLequi\subset\CLtf$ denote the systems $Z=(X,Y)$ equivariant under the involution
\[
S(x,y,z)=(-y,-x,-z),\qquad Y=S\circ X\circ S.
\]
\end{definition}

Equivariance makes the lower flight the image of an upper flight under $S$. A set $M\subset\R^3$, in particular a periodic orbit or a torus, is \emph{symmetric} if $S(M)=M$.

\begin{remark}\label{rem:fix_S}
The involution $S$ is a half-turn about $\Fix(S)=\{(x,-x,0)\mid x\in\R\}\subset\Sigma$. A translation $p\mapsto p+q$ commutes with $S$ if and only if $q\in\Fix(S)$. Since $f\circ S=-f$, equivariance gives $Yf=-(Xf)\circ S$ and $Y^2f=-(X^2f)\circ S$. Thus $S$ exchanges the two tangency lines, fixes their intersection $p_{\mathrm{tf}}\in\Fix(S)$ and preserves visibility.
\end{remark}

\subsection{Normal form}\label{subsec:canonical}

Translation of the two-fold to the origin preserves equivariance. Since the tangency lines meet transversally, the normal components of the fields give independent coordinates on $\Sigma$. Their signs identify the crossing quadrants, and equivariance reduces the normalization to the upper field.

\begin{proposition}\label{prop:canonical_form}
Let $Z=(X,Y)\in\CLequi$. There is a global affine change of coordinates preserving $\Sigma^\pm$ and commuting with $S$, together with a positive constant rescaling of time, that carries $Z$ to the normal form $Z_\kappa=(X_\kappa,Y_\kappa)$,
	\begin{equation}\label{eq:residual_normal_form}
		\begin{aligned}
			X_\kappa(x,y,z)
			&=\bigl(
			\lambda x-\kappa y-
			\left(H\left((\lambda-\mu)^2+1\right)-\lambda\kappa\right)z+H,\;
			2\mu y-(1+\mu^2)z+1,\;y
			\bigr),\\
			Y_\kappa(x,y,z)&=S\circ X_\kappa\circ S(x,y,z).
		\end{aligned}
	\end{equation}
Here $\kappa\in\R$ is the shear parameter and the normalized eigenvalues are $\lambda,\mu\pm i$. The focal plane $W_\kappa^X=\{x-Hy+(\kappa+H(2\mu-\lambda))z=0\}$ meets $\Sigma$ along the focal line $x=Hy$ of inclination $H$. The half-space shears
\begin{equation}\label{eq:residual_shear_maps}
T_+^\kappa(x,y,z)=(x+\kappa z,y,z),\qquad T_-^\kappa(x,y,z)=(x,y+\kappa z,z)
\end{equation}
satisfy $T_-^\kappa=S\circ T_+^\kappa\circ S$ and fix $\Sigma$ pointwise. Together they define a piecewise-affine homeomorphism $T^\kappa$ commuting with $S$ and carrying the flights of $Z_\kappa$ to those of $Z_0$, whose upper field is
\begin{equation}\label{eq:canonical}
X_0(x,y,z)=\bigl(\lambda x-H\bigl((\lambda-\mu)^2+1\bigr)z+H,\ 2\mu y-(1+\mu^2)z+1,\ y\bigr),
\end{equation}
with $Y_0=S\circ X_0\circ S$ and focal plane $W_0^X=\{x-Hy+H(2\mu-\lambda)z=0\}$. The systems $Z_\kappa$ and $Z_0$ have the same normalized return times and endpoints on $\Sigma$, so their crossing return maps agree.
\end{proposition}
\begin{proof}
Using the affine extensions of both fields, take $(Yf,Xf,f)$ as coordinates. Transversality of $L_X$ and $L_Y$ makes the change invertible. It sends the two-fold to the origin, preserves the half-spaces and commutes with $S$. In these coordinates $\dot z=y$ for the upper field. On $y=z=0$ the affine function $\dot y=X^2f$ is positive for every $x$ and hence constant, say $\Lambda>0$. Thus the $(y,z)$-subsystem is autonomous.

If the eigenvalues are $\lambda_0$ and $\alpha\pm i\Omega$, $\Omega>0$, the trace and determinant of the planar subsystem give $\dot y=2\alpha y-(\alpha^2+\Omega^2)z+\Lambda$.

Rescaling time by $\Omega$ and replacing $(x,y,z)$ by $(\Omega x,\Omega y,\Omega^2z)/\Lambda$ gives the last two components of~\eqref{eq:residual_normal_form}, with $\mu=\alpha/\Omega$. The first is $\lambda x-\kappa y+Cz+D$, where $\lambda=\lambda_0/\Omega$. Since $r^X$ passes through the origin and differs from $L_X$, the focal plane has equation $\xi=x-Hy+cz=0$. Comparing coefficients in $X_\kappa\xi=\lambda\xi$ gives $D=H$, $c=\kappa+H(2\mu-\lambda)$ and $C=\lambda\kappa-H((\lambda-\mu)^2+1)$.

Along $X_\kappa$, the change $x\mapsto x+\kappa z$ removes $\kappa$ from the equations. Equivariance gives the lower shear, and both shears fix $\Sigma$ pointwise.
\end{proof}

The shear preserves the endpoints and durations of crossing flights. The shapes of the flights in space still depend on $\kappa$. In particular, the symmetric cycle $\gamma_\kappa$ of~\cite{FerreiraGlobal2026} is recovered from $\gamma_H$ by $\gamma_\kappa=T^{-\kappa}(\gamma_H)$. This allows the crossing analysis to be carried out for $Z_0$ in~\eqref{eq:family}.

\begin{figure}[H]
\centering
\begin{subfigure}[H]{0.4\linewidth}
\centering
\includegraphics[width=\linewidth]{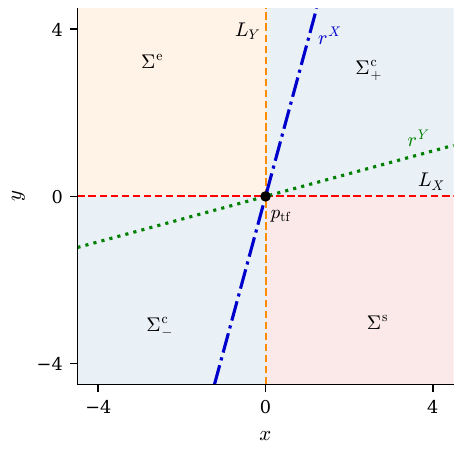}
\caption{Regions of $\Sigma$.}
\end{subfigure}\hfill
\begin{subfigure}[H]{0.43\linewidth}
\centering
\includegraphics[width=\linewidth]{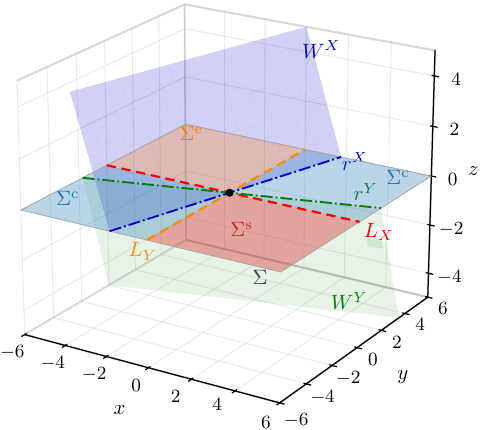}
\caption{Focal planes and their traces on $\Sigma$.}
\end{subfigure}
\caption{The tangency lines $L_X$ and $L_Y$ meet at the visible--visible two-fold. Blue, red and orange mark the crossing, attracting sliding and escaping regions on $\Sigma$, respectively. The focal planes $W^X$ and $W^Y$ meet $\Sigma$ along $r^X$ and $r^Y$.}
\label{fig:geometry}
\end{figure}

\begin{remark}\label{rem:canonical_regions}
In the coordinates of Proposition~\ref{prop:canonical_form}, both $Z_\kappa$ and $Z_0$ satisfy $Xf=y$ and $Yf=x$ on $\Sigma$. Hence $L_X=\{y=z=0\}$, $L_Y=\{x=z=0\}$, and the switching regions are the open quadrants $\Sigma^{\mathrm{c}}=\{xy>0\}$, $\Sigma^{\mathrm{s}}=\{x>0>y\}$ and $\Sigma^{\mathrm{e}}=\{y>0>x\}$. The crossing region has the two components $\Sigma^{\mathrm{c}}_+=\{x>0,\ y>0\}$ and $\Sigma^{\mathrm{c}}_-=\{x<0,\ y<0\}$, crossed upward and downward, respectively. Under the identification $(x,y,0)\leftrightarrow(x,y)$ of $\Sigma$ with $\R^2$, the restriction of $S$ reads $S(x,y)=(-y,-x)$, exchanging $\Sigma^{\mathrm{c}}_+$ and $\Sigma^{\mathrm{c}}_-$ and mapping each of $\Sigma^{\mathrm{s}}$ and $\Sigma^{\mathrm{e}}$ onto itself (Figure~\ref{fig:geometry}).
\end{remark}

The focal lines lie in distinct positions in the crossing region, restricting the admissible inclinations.

\begin{proposition}\label{cor:admissible_H}
Every $Z\in\CLequi$ written in the canonical form~\eqref{eq:canonical} has $H\in(0,1)\cup(1,\infty)$.
\end{proposition}

\begin{proof}
By Remark~\ref{rem:canonical_regions}, $Xf\,Yf=xy$ on $\Sigma$, while $r^X=\{x=Hy,\ z=0\}$ and $r^Y=\{y=Hx,\ z=0\}$. Since $r^X\setminus\{0\}\subset\Sigma^{\mathrm{c}}$, a point $(Hy,y,0)$ of $r^X$ with $y\neq0$ satisfies $Hy^2>0$, so $H>0$. Since $r^X\neq r^Y$, also $H\neq1$.
\end{proof}

In normalized coordinates, increasing $H$ from zero to one turns the two focal lines towards the diagonal $x=y$ through equal angles in opposite directions. The fold lines remain fixed, and at $H=1$ the two focal lines coincide. The analysis that follows assumes $\lambda<0<\mu$, so that trajectories contract towards the focal planes and expand within them. The return combines both effects during a flight.

\FloatBarrier
\section{Flights, the reduced return map and the symmetric cycle}\label{sec:model}

A symmetric cycle with two crossings closes when a flight from $p\in\Sigma^{\mathrm{c}}_+$ first returns to $\Sigma$ at $S(p)$. Solving the endpoint equations alone could select a later intersection with the plane. The autonomous planar subsystem singles out the first one and determines the flight time independently of the departure abscissa.

\begin{lemma}\label{lem:flight}
Let $\lambda<0<\mu$. The function $y_0$ in~\eqref{eq:xy0} is a strictly decreasing bijection from $(\pi,2\pi)$ onto $\R$, with unique zero $\tau_{\mathrm g}$. From $(x,y,0)\in\Sigma$ with $y\ge0$, the $X$-trajectory has height
\[
z(t)=\zeta_\mu\bigl(1-e^{\mu t}(\cos t-\mu\sin t)\bigr)+y\,e^{\mu t}\sin t
\]
and first returns transversally to $\Sigma$ at $\tau_X(y)=y_0^{-1}(y)$. The return time $\tau_X$ is a strictly decreasing bijection from $[0,\infty)$ onto $(\pi,\tau_{\mathrm g}]$ and extends analytically to a neighborhood of $[0,\infty)$. The return point is
\[
\Pi_X(x,y,0)=\bigl(Hg(y)+e^{\lambda\tau_X(y)}(x-Hy),g(y),0\bigr),
\]
where the return ordinate and its derivative are
\[
g(y)=-x_0(\tau_X(y))<0,\qquad g'(y)=\frac{y\,e^{2\mu\tau_X(y)}}{g(y)}.
\]
\end{lemma}

\begin{proof}
Solving the $(y,z)$-subsystem gives the stated height. For $0<t\le\pi$ the contribution from the initial ordinate is nonnegative, and the height for $y=0$ increases from zero since its derivative is $e^{\mu t}\sin t$. For $\pi<t<2\pi$,
\[
 z(t)=e^{\mu t}\sin t\,\bigl(y-y_0(t)\bigr),\qquad
 y_0'(t)=\frac{e^{-\mu t}(\cos t+\mu\sin t)-1}{(1+\mu^2)\sin^2t}<0.
\]
Indeed, $\sin t<0$ and $\cos t\le1$ there. As $y_0$ decreases from $+\infty$ to $-\infty$, the first positive zero of $z$ is $\tau_X(y)=y_0^{-1}(y)$. This inverse is analytic also at $y=0$. Differentiating the factored height at its zero gives $g(y)=\dot z(\tau_X(y))=-x_0(\tau_X(y))<0$.

Along the flight, $\xi=x-Hy+H(2\mu-\lambda)z$ satisfies $\dot\xi=\lambda\xi$. At both endpoints $\xi=x-Hy$, which gives the return abscissa. Finally, the planar flow multiplies oriented area by $e^{2\mu t}$. Applying its differential to the section tangent and the initial velocity gives
\[
 g'(y)g(y)=e^{2\mu\tau_X(y)}y,
\]
since differentiating the return time adds only a multiple of the final velocity to the first vector. The identity extends to $y=0$ by continuity.
\end{proof}

\begin{figure}[H]
\centering
\begin{subfigure}[H]{0.39\linewidth}
\centering
\includegraphics[width=\linewidth]{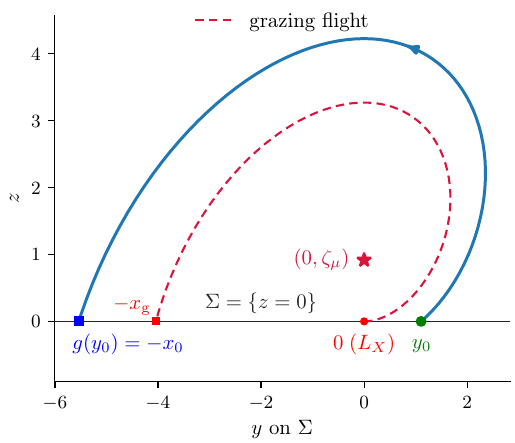}
\caption{First returns in the $(y,z)$-plane.}
\end{subfigure}
\hfill
\begin{subfigure}[H]{0.43\linewidth}
\centering
\includegraphics[width=\linewidth]{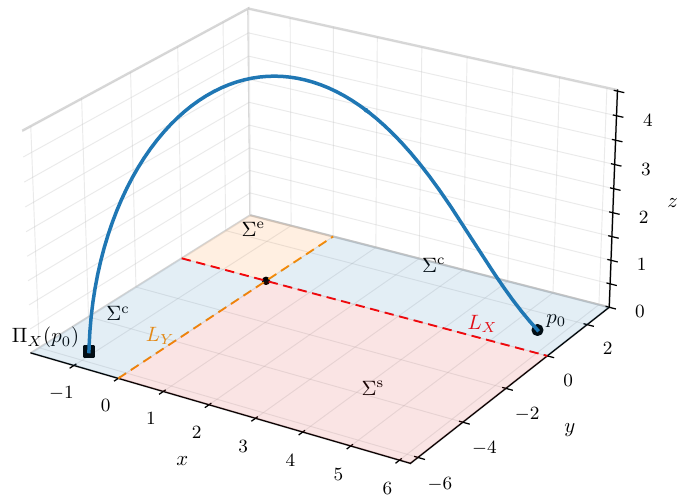}
\caption{Flight from $p_0$ to $\Pi_X(p_0)$.}
\end{subfigure}
\caption{For $\mu=0.3$, the flight in (b) projects onto the solid arc in (a), from $y_0$ to $g(y_0)=-x_0$. The dashed arc starts at the fold and returns at $-x_{\mathrm g}$. The star marks the focus $(0,\zeta_\mu)$.}
\label{fig:flights}
\end{figure}

Increasing the initial ordinate shortens the flight and increases the magnitude of the return ordinate. Figure~\ref{fig:flights} illustrates this relation. The flight from $y=0$ leaves $\Sigma$ tangentially and takes the longest time to return, $\tau_{\mathrm g}$. Write $x_{\mathrm g}=x_0(\tau_{\mathrm g})=-g(0)$ for the magnitude of its return ordinate.

The planar projection leaves one coordinate to recover. Between departure and arrival the quantity $x-Hy$ is multiplied by $e^{\lambda\tau_X(y)}$. This gives the arrival abscissa and hence decides whether the flight ends at a crossing.

\begin{definition}\label{def:reduced}
For $p=(x,y,0)$ with $y\ge0$, the \emph{$X$-half-return map} is $\Pi_X(p)=\varphi_X(\tau_X(y),p)$. For $x>0$ this is the endpoint of the $X$-flight from $p$. Set $b(y)=e^{\lambda\tau_X(y)}$. The \emph{reduced return map} $F_H=S\circ\Pi_X$, written $F$ for fixed $H$, is
\begin{equation}\label{eq:F}
F(x,y)=\bigl(-g(y),\ -Hg(y)-b(y)(x-Hy)\bigr),\qquad y\ge0.
\end{equation}
For $p\in\Sigma^{\mathrm{c}}_+$ the endpoint is $S(F(p))$. Since $-g(y)>0$, a positive second coordinate of $F(p)$ gives a downward crossing, a zero gives a tangency to $Y$, and a negative value gives a point of $\Sigma^{\mathrm{s}}$. If $p$, $F(p)$ and $F^2(p)$ all lie in $\Sigma^{\mathrm{c}}_+$, equivariance gives the full return $\Pi_Y\circ\Pi_X=S\circ\Pi_X\circ S\circ\Pi_X=F^2$, where $\Pi_Y$ is the corresponding $Y$-half-return. At a fixed point of $F$ in $\Sigma^{\mathrm{c}}_+$ the eigenvalues of $D(F^2)$ are the \emph{nontrivial Floquet multipliers} of the symmetric orbit.
\end{definition}

The first component of the reduced map depends only on $y$, fixing the current abscissa in terms of the previous ordinate. As long as the iterates $(x_n,y_n)$ are defined, their coordinates satisfy $x_n=-g(y_{n-1})$ and the scalar recurrence
\begin{equation}\label{eq:recurrence}
y_{n+1}=-Hg(y_n)+b(y_n)\bigl(g(y_{n-1})+Hy_n\bigr).
\end{equation}
Since the ordinate determines the duration of a flight, this recurrence also relates consecutive flight times. That description will allow the area change near the cycle to be averaged over nearby flights.

The first component of $F$ also answers a geometric question. Could distinct points of an invariant curve on $\Sigma$ reach the same endpoint and cause the surface swept out by their flights to intersect itself?

\begin{lemma}\label{lem:Finj}
The reduced map $F$ is injective on $\R\times[0,\infty)$ and restricts to an orientation-preserving analytic diffeomorphism from $\{y>0\}$ onto its image, which is open in $\Sigma$. Moreover, $F(\R\times[0,\infty))\subset\{x>0\}$. Consequently, every invariant set $K\subset\R\times[0,\infty)$ satisfying $F(K)=K$ is contained in $\{x>0\}$.
\end{lemma}

\begin{proof}
By Lemma~\ref{lem:flight}, $-g$ is positive and strictly increasing on $[0,\infty)$. Thus the first component of $F$ determines $y$, and the second determines $x$ since its slope is $-b(y)<0$. On $\{y>0\}$, $\det DF=-b(y)g'(y)>0$, so injectivity and the analytic inverse function theorem yield an orientation-preserving analytic diffeomorphism onto an open image in $\Sigma$. Every set satisfying $F(K)=K$ lies in the image of $F$, hence in $\{x>0\}$.
\end{proof}

Thus each point in the image determines a unique departure, and a fixed point with positive ordinate lies in the upward crossing quadrant. The area change near this point depends on both the motion during the flight and the way it meets the section. Along the symmetric branch, for $t\in(\pi,\tau_{\mathrm g})$, the factor $e^{\lambda t}=b(y_0(t))$ describes the transverse contraction during a flight, while $y_0/x_0$ is the ratio of the absolute normal velocities at departure and arrival. Direct differentiation of~\eqref{eq:xy0} yields the coupled relations
\begin{equation}\label{eq:xy0_ode}
x_0'(t)=\frac{e^{\mu t}y_0(t)}{\sin t}<0,\qquad
y_0'(t)=\frac{e^{-\mu t}x_0(t)}{\sin t}<0,
\end{equation}
as well as the first-order identities
\begin{equation}\label{eq:xy0_linear}
x_0'(t)+(\cot t-\mu)x_0(t)=-1,\qquad
y_0'(t)+(\cot t+\mu)y_0(t)=-1.
\end{equation}

\begin{proof}[Proof of Theorem~\ref{thm:crossing}]
A symmetric crossing periodic orbit of simple period has contacts $p\in\Sigma^{\mathrm{c}}_+$ and $S(p)\in\Sigma^{\mathrm{c}}_-$. Hence $\Pi_X(p)=S(p)$, or equivalently $F(p)=p$. Conversely, by Lemma~\ref{lem:Finj}, a fixed point $(x,y)$ with $y>0$ lies in $\Sigma^{\mathrm{c}}_+$, and its $X$-flight and the symmetric $Y$-flight form a crossing orbit of least period $2\tau_X(y)$. For $t=\tau_X(y)\in(\pi,\tau_{\mathrm g})$, the first fixed-point equation gives $x=x_0(t)$ and $y=y_0(t)$.

The second fixed-point equation is $H(x_0+e^{\lambda t} y_0)=y_0+e^{\lambda t} x_0$, equivalent to $H=\eta(t)$. Moreover, Lemma~\ref{lem:flight} gives $\det N=-e^{\lambda t} g'(y_0)=e^{(\lambda+2\mu)t}y_0/x_0$.

From~\eqref{eq:xy0}, on $(\pi,\tau_{\mathrm g})$ one has $\sin t<0$ and
\[
x_0(t)-e^{\mu t}y_0(t)=\zeta_\mu\frac{(e^{\mu t}-1)(1+\cos t)-\mu(e^{\mu t}+1)\sin t}{-\sin t}>0.
\]
Hence $x_0>e^{\mu t}y_0>y_0>0$, and in particular $0<y_0/x_0<e^{-\mu t}<1$. Dividing the identities in~\eqref{eq:xy0_linear} by $x_0$ and $y_0$ and subtracting eliminates $\cot t$, yielding
\[
\frac{d}{dt}\log\frac{y_0}{x_0}=\frac{y_0'}{y_0}-\frac{x_0'}{x_0}=-2\mu+\frac{1}{x_0}-\frac{1}{y_0}<0.
\]
Differentiating~\eqref{eq:xyeta} and the expression for $\det N$ gives
\begin{equation}\label{eq:dlogdet}
\begin{aligned}
 \partial_t\eta
 &=\frac{(1-e^{2\lambda t})(x_0y_0'-y_0x_0')+\lambda e^{\lambda t}(x_0^2-y_0^2)}
 {(x_0+e^{\lambda t} y_0)^2}<0,\\
 \partial_t\log\det N&=\lambda+\frac{1}{x_0}-\frac{1}{y_0}<0.
\end{aligned}
\end{equation}

As $t\downarrow\pi$,~\eqref{eq:xy0} gives $x_0(t)\sim\zeta_\mu(e^{\mu\pi}+1)/(t-\pi)$ and $y_0(t)\sim\zeta_\mu(1+e^{-\mu\pi})/(t-\pi)$, so $y_0/x_0\to e^{-\mu\pi}$, yielding $\eta\to H_\infty$ and $\det N\to e^{(\lambda+\mu)\pi}$. As $t\uparrow\tau_{\mathrm g}$, $y_0\to0$ and $x_0\to x_{\mathrm g}>0$, so $y_0/x_0\to0$, giving $\eta\to H_{\mathrm g}$ and $\det N\to0$. The strict inequalities in~\eqref{eq:dlogdet} establish the stated bijection, the uniqueness of the fixed point and the strict increase of its determinant with $H$.

Since
\[
 1-\eta=\frac{(1-y_0/x_0)(1-e^{\lambda t})}{1+e^{\lambda t} y_0/x_0},
\]
the closing inclination is less than one throughout the branch. Both factors in the numerator have positive limits as $t\downarrow\pi$, so $H_\infty<1$ as well. This excludes the case $H>1$ allowed by Proposition~\ref{cor:admissible_H}.
\end{proof}
As the inclination increases, the branch extends from grazing to arbitrarily large amplitudes. Along it, the area factor on the section combines the change of volume during a flight with the ratio of the normal speeds at its endpoints. Only for $-\mu<\lambda<0$ does its upper limit exceed one. This identifies the range in which the cycle can lose stability through a nonreal pair.

\section{The bifurcation surface and its nonresonant region}\label{sec:surface}

The nontrivial Floquet multipliers of the symmetric orbit are the eigenvalues of $N^2$. When $|\tr N|<1+\det N$, the cycle is hyperbolic and attracting for $\det N<1$ and hyperbolic and repelling for $\det N>1$. Strict monotonicity locates the unique inclination where $\det N=1$, but the derivative could still vanish there. A Neimark--Sacker bifurcation requires a transversal crossing and a nonreal pair away from strong resonances.

\begin{proposition}\label{prop:surface}
For $\mu>0$ and $-\mu<\lambda<0$, the unique half-period $t_D\in(\pi,\tau_{\mathrm g})$ at which $\det N=1$ depends analytically on $(\lambda,\mu)$. The bifurcation surface is the graph of $H_D=\eta(t_D)$ in $\mathcal P$.

Alternatively, this surface can be parametrized by the half-period through
\begin{equation}\label{eq:lambdaD}
\lambda_D(t,\mu)=\frac{1}{t}\log\frac{x_0(t)}{y_0(t)}-2\mu.
\end{equation}
For each $\mu>0$, there exists $t_0(\mu)\in(\pi,\tau_{\mathrm g})$, the zero of $\lambda_D(\cdot,\mu)$, such that $\lambda_D(\cdot,\mu)$ is a strictly increasing analytic bijection from $(\pi,t_0(\mu))$ onto $(-\mu,0)$, with inverse $t_D(\cdot,\mu)$.

Moreover, for fixed $\lambda<0<\mu$, along the family of symmetric crossing periodic orbits one has
\[
\frac{d}{dH}\log\det N=\frac{\partial_t\log\det N}{\partial_t\eta}>0.
\]
Consequently, $\det N$ crosses unity transversally at every point of the bifurcation surface, and the complex multipliers of $N$ cross the unit circle transversally wherever $|\tr N|<2$.
\end{proposition}

\begin{proof}
Along the crossing branch, write
\[
 J(t,\lambda,\mu)=\log\det N(t)=(\lambda+2\mu)t+\log\frac{y_0(t)}{x_0(t)},
\]
where the expression on the right extends to $\lambda=0$. By~\eqref{eq:dlogdet}, $J_t<0$ for $\lambda\le0$, and $J_\lambda=t>0$. Its endpoint limits are $(\lambda+\mu)\pi$ and $-\infty$. Thus $J=0$ determines a unique analytic $t_D$ for $-\mu<\lambda<0$ and a unique $t_0$ for $\lambda=0$. Solving instead for $\lambda$ gives~\eqref{eq:lambdaD}. Since $J(t,0,\mu)>0$ if and only if $t<t_0$, this branch has $\lambda_D<0$ there, with
\[
 \partial_t\lambda_D=-J_t/t>0,\qquad
 \lim_{t\downarrow\pi}\lambda_D=-\mu,\qquad \lambda_D(t_0,\mu)=0.
\]
This proves the inverse parametrization. Finally, $dJ/dH=J_t/\eta'>0$ by~\eqref{eq:dlogdet}. For a nonreal pair the common modulus is $e^{J/2}$, so the crossing is transversal.
\end{proof}

\begin{figure}[H]
    \centering
    \begin{subfigure}[b]{0.43\textwidth}
        \centering
        \includegraphics[width=\linewidth]{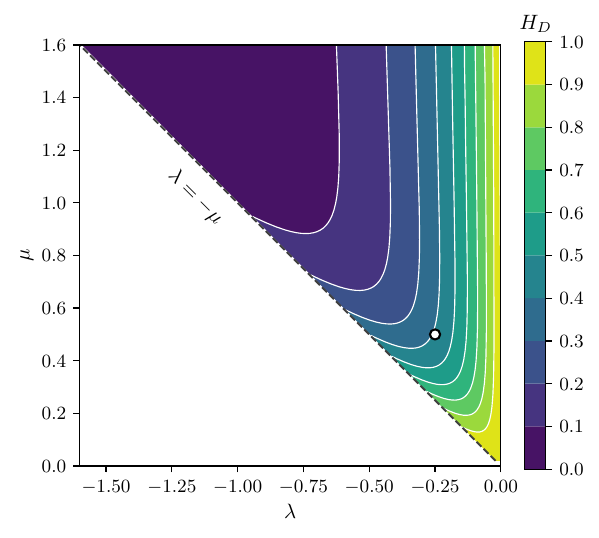}
        \caption{}
        \label{fig:surface_a}
    \end{subfigure}
    \hfill
    \begin{subfigure}[b]{0.54\textwidth}
        \centering
        \includegraphics[width=\linewidth]{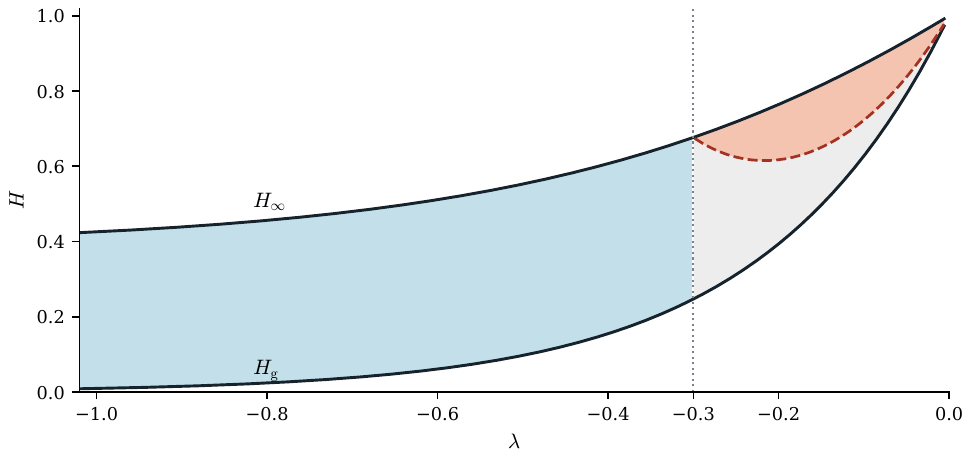}
        \caption{}
        \label{fig:surface_b}
    \end{subfigure}
    \caption{(a) The colors give the inclination $H_D$ at which $\det N=1$. White curves mark the levels $H_D=0.1,0.2,\ldots,0.9$. The circle marks $(\lambda,\mu)=(-1/4,1/2)$. (b) Slice at $\mu=0.3$ in $H_{\mathrm g}<H<H_\infty$, divided by $\lambda=-\mu$ (dotted) and $H_D$ (dashed) into $\lambda<-\mu$ (blue, attracting), $\det N>1$ (orange, unstable) and $-\mu<\lambda<0$ with $\det N<1$ (gray).}
    \label{fig:surface}
\end{figure}

For nonreal multipliers, crossing $H_D$ turns a contracting rotation into an expanding one. Figure~\ref{fig:surface}\subref{fig:surface_a} shows the level curves of $H_D$ in the $(\lambda,\mu)$-plane. On a fixed-$\mu$ slice (Figure~\ref{fig:surface}\subref{fig:surface_b}), $H_D$ joins $H_\infty$ at $\lambda=-\mu$ to $1$ at $\lambda=0$, separating $\det N<1$ below from $\det N>1$ above within $H_{\mathrm g}<H<H_\infty$, while $\det N<1$ persists for $\lambda\le-\mu$.

Transversality describes the effect of changing the inclination along the branch. At the critical inclination itself, nearby flights can be shorter or longer than $t_D$. To understand their combined effect on area, the curvature of the log determinant matters as well as its slope.

\begin{proposition}\label{prop:HD}
Let $\mu>0$ and $-\mu<\lambda<0$. Along the family of symmetric crossing periodic orbits, the determinant of $N$ is strictly log-concave with respect to the half-period, with
\begin{equation}\label{eq:logconcave}
\frac{d^2}{dt^2}\log\det N=\frac{e^{-\mu t}x_0^3-e^{\mu t}y_0^3}{x_0^2y_0^2\sin t}<0,\qquad t\in(\pi,\tau_{\mathrm g}).
\end{equation}
The function $\log\det N$ extends analytically to $t=\pi$, where it takes the value $(\lambda+\mu)\pi$ and has derivative $\lambda$.

The critical half-period $t_D$ satisfies
\begin{equation}\label{eq:tDbounds}
\pi<t_D<\min\left\{\pi+\arctan\frac{1}{\mu},\frac{\pi\mu}{|\lambda|}\right\},
\end{equation}
and the corresponding critical inclination is given by
\begin{equation}\label{eq:HDcosh}
H_D=\frac{\cosh\bigl((\lambda+\mu)t_D\bigr)}{\cosh(\mu t_D)}.
\end{equation}
\end{proposition}

\begin{proof}
Differentiating $\partial_t\log\det N=\lambda+x_0^{-1}-y_0^{-1}$ from~\eqref{eq:dlogdet} and substituting~\eqref{eq:xy0_ode} gives
\[
\frac{d^2}{dt^2}\log\det N=\frac{y_0'}{y_0^2}-\frac{x_0'}{x_0^2}=\frac{e^{-\mu t}x_0^3-e^{\mu t}y_0^3}{x_0^2y_0^2\sin t}.
\]
Since $x_0>e^{\mu t}y_0>0$, one has $e^{-\mu t}x_0^3>e^{2\mu t}y_0^3>e^{\mu t}y_0^3$, while $\sin t<0$ on $(\pi,\tau_{\mathrm g})$, proving~\eqref{eq:logconcave}. Writing
\[
\frac{y_0(t)}{x_0(t)}=\frac{e^{-\mu t}-\cos t+\mu\sin t}{e^{\mu t}-\cos t-\mu\sin t},
\]
both numerator and denominator are analytic and positive on $[\pi,\tau_{\mathrm g})$, with values $e^{-\mu\pi}+1$ and $e^{\mu\pi}+1$ at $t=\pi$. Thus $\log\det N$ extends analytically to $t=\pi$, where it equals $(\lambda+\mu)\pi$ and, since $x_0,y_0\to+\infty$, has derivative $\lambda$ by~\eqref{eq:dlogdet}.

At $t=\pi+\arctan(1/\mu)$ one has $\cos t=\mu\sin t$. Hence~\eqref{eq:xy0} gives $y_0(t)=\zeta_\mu e^{-\mu t}/(-\sin t)>0$ and
\[
 \det N(t)=\frac{e^{\lambda t}}{1-2\mu e^{-\mu t}\sin t}<1.
\]
Thus $t_D<t<\tau_{\mathrm g}$ by the strict decrease of the determinant. Moreover, strict concavity gives
\[
\log\det N<(\lambda+\mu)\pi+\lambda(t-\pi)=\mu\pi+\lambda t
\]
for $t\in(\pi,\tau_{\mathrm g})$. Evaluating at $t_D$, where $\log\det N=0$, gives $t_D<\pi\mu/|\lambda|$. Together with Proposition~\ref{prop:surface}, these inequalities establish~\eqref{eq:tDbounds}.

Finally, on the bifurcation surface one has $y_0(t_D)/x_0(t_D)=e^{-(\lambda+2\mu)t_D}$. Dividing the numerator and denominator in~\eqref{eq:xyeta} by $x_0(t_D)$ at $t=t_D$ gives
\[
H_D=\frac{e^{-(\lambda+2\mu)t_D}+e^{\lambda t_D}}{1+e^{-2\mu t_D}}=\frac{\cosh\bigl((\lambda+\mu)t_D\bigr)}{\cosh(\mu t_D)},
\]
which establishes~\eqref{eq:HDcosh}.
\end{proof}

Strict log-concavity implies that equal variations of the flight time on either side of its critical value decrease the mean logarithmic area change. This will contribute to the sign of the Lyapunov coefficient. Formulas~\eqref{eq:lambdaD} and~\eqref{eq:HDcosh} give the explicit parametrization of the bifurcation surface by $(t,\mu)$, with
\[
H_D=\frac{e^{\mu t}y_0(t)/x_0(t)+e^{-\mu t}x_0(t)/y_0(t)}{2\cosh(\mu t)}.
\]

For fixed $(\lambda,\mu)$, the bounds in~\eqref{eq:tDbounds} provide a starting point for Newton's method applied to $\log\det N=0$. By strict concavity and monotonicity of $\log\det N$, Newton's iteration starting at this bound decreases monotonically to $t_D$ and converges quadratically. The zero of the chord joining the graph at $t=\pi$ and at the starting point provides a lower bound for $t_D$. Since the function $t\mapsto\cosh((\lambda+\mu)t)/\cosh(\mu t)$ is strictly decreasing, the corresponding bounds on $H_D$ follow directly from~\eqref{eq:HDcosh}.

The same parametrization describes how each fixed-$\mu$ slice approaches its endpoints. The implicit function theorem gives
\[
t_D=\pi+\frac{\pi}{\mu}(\lambda+\mu)+O((\lambda+\mu)^2)
\]
and
\[
H_D=\frac{1-\pi\tanh(\mu\pi)(\lambda+\mu)}{\cosh(\mu\pi)}+O((\lambda+\mu)^2)
\]
as $\lambda\to-\mu^+$, whereas
\[
H_D=1+\lambda t_0(\mu)\tanh(\mu t_0(\mu))+O(\lambda^2)
\]
as $\lambda\to0^-$.

The determinant now identifies the critical inclination for each pair of eigenvalues. To decide whether the linearized return is a rotation in suitable coordinates, it remains to determine the trace. On $\det N=1$ with $|\tr N|\le2$, the eigenvalues are $e^{\pm i\theta}$ with $2\cos\theta=\tr N$. The $1\!:\!1$, $1\!:\!2$, $1\!:\!3$ and $1\!:\!4$ resonances of $F$ correspond to $\tr N=2,-2,-1,0$, respectively.

The distinction between $F$ and the full return matters here. Squaring doubles the angle, so $\tr N=1$ and $\tr N=\pm\sqrt{2}$ give $1\!:\!3$ and $1\!:\!4$ resonances of $F^2$, respectively. These values are admissible for $F$. In a complex normal-form coordinate $\zeta$ for $F$ at a point of $\mathcal R$, the only nonlinear term through degree three is proportional to $\zeta|\zeta|^2$. Composing this form with itself preserves that property, so the resonant monomials $\bar\zeta^2$ and $\bar\zeta^3$ are absent from the full return in these coordinates.

On the bifurcation surface,~\eqref{eq:lambdaD} gives $e^{\lambda_D t}=e^{-2\mu t}x_0/y_0$. Since $-\mu<\lambda_D<0$, one has $e^{-\mu t}<e^{\lambda_D t}<1$. Expressing $b$ and $H$ in terms of $(t,\mu)$ leaves the dependence on $\lambda$ in the trace only through the derivative of $b$. The resonance conditions can thus be expressed as equations relating $|\lambda_D|$ to explicit functions of $(t,\mu)$.

\begin{proposition}\label{prop:trace}
At a point of the bifurcation surface parametrized by $(t,\mu)$, one has
\begin{equation}\label{eq:trace}
\begin{gathered}
\tr N=2k_0-|\lambda_D|\frac{\sin t\,(y_0^2-x_0^2)}{2x_0y_0\cosh(\mu t)},\\
2k_0=2H_D\cosh(\lambda_D t)=1+\frac{\cosh((\mu+2\lambda_D)t)}{\cosh(\mu t)}.
\end{gathered}
\end{equation}
The term $2k_0$ is the positive contribution to the trace. Moreover, $\tr N<2k_0<2$ throughout the surface, and for fixed $\mu>0$ one has $\tr N\to2$ as $\lambda_D\to-\mu^+$ and as $\lambda_D\to0^-$. To express the resonance levels, define
\begin{equation}\label{eq:LamStar}
D_2=\frac{4x_0y_0\cosh(\mu t)}{\sin t\,(y_0^2-x_0^2)},\qquad
\Lambda^*=k_0D_2=\frac{4k_0x_0y_0\cosh(\mu t)}{\sin t\,(y_0^2-x_0^2)}.
\end{equation}
Here $\Lambda^*$ and $\Lambda^*+D_2$ correspond to the trace levels $0$ and $-2$, respectively. More generally, for $j\in\{0,1,2\}$,
\[
\tr N>-j\iff|\lambda_D|<\Lambda^*+\frac{j}{2}D_2,\qquad
\tr N=-j\iff|\lambda_D|=\Lambda^*+\frac{j}{2}D_2.
\]
\end{proposition}

\begin{proof}
Differentiating~\eqref{eq:F} gives $\tr N=H(b-g')+b'(Hy_0-x_0)$, with $b,g',b'$ evaluated at $y_0$. On the bifurcation surface it becomes
\[
\tr N=2H_D\cosh(\lambda_D t)+b'(y_0)(H_Dy_0-x_0),
\]
since $b(y_0)=e^{\lambda_D t}$ and $-g'(y_0)=e^{-\lambda_D t}$. By Lemma~\ref{lem:flight} and~\eqref{eq:xy0_ode},
\[
b'(y_0)=\lambda_D e^{\lambda_D t}\tau_X'(y_0)=\frac{\lambda_D e^{\lambda_D t}}{y_0'(t)}=\frac{\lambda_D e^{(\lambda_D+\mu)t}\sin t}{x_0}.
\]
Using $H_D=(y_0+e^{\lambda_D t} x_0)/(x_0+e^{\lambda_D t} y_0)$ and $e^{\lambda_D t}=e^{-2\mu t}x_0/y_0$ yields
\[
H_Dy_0-x_0=\frac{y_0^2-x_0^2}{x_0+e^{\lambda_D t} y_0}=-\frac{x_0^2-y_0^2}{x_0(1+e^{-2\mu t})}.
\]
Multiplying by $b'(y_0)$ and substituting $e^{\lambda_D t}/x_0^2=e^{-2\mu t}/(x_0y_0)$ and $e^{-\mu t}/(1+e^{-2\mu t})=1/(2\cosh(\mu t))$ gives the first identity in~\eqref{eq:trace}.

By~\eqref{eq:HDcosh} and the product formula for hyperbolic cosines,
\[
 2k_0=2H_D\cosh(\lambda_D t)
 =1+\frac{\cosh((\mu+2\lambda_D)t)}{\cosh(\mu t)}.
\]
Since $|\mu+2\lambda_D|<\mu$, one has $1<2k_0<2$. The term subtracted from $2k_0$ in~\eqref{eq:trace} is positive, so $\tr N<2k_0$. At both ends of the slice $2k_0\to2$. The second term in~\eqref{eq:trace} tends to zero as $\lambda_D\to-\mu^+$ since $t\downarrow\pi$ and $x_0/y_0\to e^{\mu\pi}$, and as $\lambda_D\to0^-$ since $t\to t_0(\mu)<\tau_{\mathrm g}$.

Finally, the definitions in~\eqref{eq:LamStar} give
\[
\tr N=\frac{2}{D_2}\bigl(\Lambda^*-|\lambda_D|\bigr).
\]
Since $D_2>0$, the stated equivalences follow.
\end{proof}

The trace stays below $2$ and approaches it at both ends of each slice. The $1\!:\!1$ resonance is therefore excluded in the interior. As the trace decreases from $2$, the first strong resonance occurs at $\tr N=0$, where the angle reaches $\pi/2$.

\begin{definition}\label{def:regions}
Let $\mathcal R_0\subset\mathcal R$ denote the subregion characterized by $\tr N\in(0,2)$, or equivalently, $|\lambda_D|<\Lambda^*$.
\end{definition}

Both ends of every fixed-$\mu$ slice thus have relative neighborhoods in $\mathcal R_0$. Whether the whole slice lies there depends on its minimum trace. Comparing slices at the same $\lambda$ would also change the critical flight time. Keeping $\lambda_D t$ fixed instead holds the transverse contraction $e^{\lambda_D t}$ constant.

\begin{lemma}\label{lem:contraction}
For each $\mu>0$, the map $t\mapsto\lambda_D(t,\mu)t$ is a strictly increasing analytic bijection from $(\pi,t_0(\mu))$ onto $(-\mu\pi,0)$, with
\[
\frac{\partial}{\partial t}(\lambda_D t)=\frac{1}{y_0(t)}-\frac{1}{x_0(t)}>0.
\]
Moreover, $t_0$ is analytic on $(0,\infty)$, and $(\lambda_D t,\mu)$ constitute analytic coordinates on the bifurcation surface.

In these coordinates, with $t$ denoting the corresponding half-period, the trace is expressed using the positive functions $K$ and $M$ of $(\lambda_D t,\mu)$ as
\begin{equation}\label{eq:trKM}
\begin{gathered}
\tr N=K+\lambda_D t M,\qquad
K=2k_0=(1+e^{2\lambda_D t})\left(1+\frac{e^{-2\lambda_D t}-1}{1+e^{2\mu t}}\right),\\
M=\frac{\sin t\,(1-e^{2(2\mu+\lambda_D)t})}{t(e^{2\mu t}+1)e^{(\mu+\lambda_D)t}}=\frac{\sin t\,(y_0^2-x_0^2)}{2tx_0y_0\cosh(\mu t)}.
\end{gathered}
\end{equation}
\end{lemma}

\begin{proof}
By~\eqref{eq:lambdaD}, $\lambda_D t=\log(x_0/y_0)-2\mu t$. The logarithmic derivative computed in the proof of Theorem~\ref{thm:crossing} gives the stated derivative. As $t\downarrow\pi$ one has $\lambda_D t\to-\mu\pi$, while $\lambda_D t=0$ at $t=t_0(\mu)$. Since the derivative remains positive there, the implicit function theorem gives the analyticity of $t_0$ and of the inverse change of coordinates. Substituting $x_0/y_0=e^{(2\mu+\lambda_D)t}$ in~\eqref{eq:trace} gives~\eqref{eq:trKM}.
\end{proof}

In the coordinates $(\lambda_D t,\mu)$, the bifurcation surface is represented by the open set
\[
\mathcal U=\{(\lambda_D t,\mu)\mid \mu>0,\ -\mu\pi<\lambda_D t<0\}.
\]
As $\mu$ increases, the interval $(-\mu\pi,0)$ expands. Comparing the trace at fixed $\lambda_D t$ on these nested intervals will determine how its minimum varies from one slice to the next.

\begin{lemma}\label{lem:monotone}
On the bifurcation surface, fix the logarithm $\lambda_D t<0$ of the transverse contraction factor. Then
\[
 \frac{d}{d\mu}\tr N<0\qquad\text{for }\mu>-\lambda_D t/\pi.
\]
\end{lemma}

\begin{proof}
By~\eqref{eq:xy0}, the constraint $x_0/y_0=e^{(2\mu+\lambda_D)t}$ takes the form
\[
 \cos t\sinh\left(\frac{(2\mu+\lambda_D)t}{2}\right)
 -\mu\sin t\cosh\left(\frac{(2\mu+\lambda_D)t}{2}\right)
 =\sinh\left(\frac{\lambda_D t}{2}\right).
\]
Write $T=\tanh((2\mu+\lambda_D)t/2)$ and $\chi=\cot t-1/t$. Since the right-hand side is negative and $\sin t<0$,
\[
 \cot t>\frac{\mu}{T}>\frac1t,
\]
where the last inequality follows from $0<T<(2\mu+\lambda_D)t/2<\mu t$. Thus $\chi>0$.

Dots denote differentiation in $\mu$ at fixed $\lambda_D t$. The derivative of $(2\mu+\lambda_D)t/2$ is then $t+\mu\dot t$. Differentiating the constraint gives
\[
 (T+\mu\chi)\dot t=(\chi-\mu T)(t+\mu\dot t),\qquad
 \dot t=\frac{t(\chi-\mu T)}{(1+\mu^2)T}.
\]
Hence $t+\mu\dot t=t(T+\mu\chi)/((1+\mu^2)T)>0$, so the expression for $K$ in~\eqref{eq:trKM} gives $\dot K<0$.

For the second term in~\eqref{eq:trKM}, write
\[
 M=\frac{|\sin t|\sinh((2\mu+\lambda_D)t)}{t\cosh(\mu t)}.
\]
The logarithmic derivative of $|\sin t|/t$ with respect to $t$ is $\chi$, so
\[
 \begin{aligned}
 \frac{\dot M}{M}
 &=\chi\dot t+\bigl(2\coth((2\mu+\lambda_D)t)-\tanh(\mu t)\bigr)(t+\mu\dot t)\\
 &>\chi\dot t+t+\mu\dot t
 =\frac{t\bigl(T+\chi^2+\mu\chi(1-T)\bigr)}{(1+\mu^2)T}>0
 \end{aligned}
\]
since $0<T<1$. As $\lambda_D t<0$, it follows that $\dot K+\lambda_D t\dot M<0$.
\end{proof}

Thus at a fixed contraction factor, increasing the expansion rate increases the rotation angle as long as the pair remains nonreal. Each resonance first appears when the minimum of $\tr N$ on a constant-$\mu$ slice reaches the corresponding trace value. Lemma~\ref{lem:monotone} orders these minima, and estimates at $\mu=1/2$ and $\mu=3/2$ bracket the three thresholds.

\begin{proof}[Proof of Theorem~\ref{thm:thresholds}]
By Proposition~\ref{prop:trace} and Lemma~\ref{lem:contraction}, the trace extends continuously to both endpoints of each slice, equals $2$ there and is strictly below $2$ in the interior. Since the compact interval $[-\mu\pi,0]$ varies continuously with $\mu$, the function
\[
m_{\mathrm{tr}}(\mu)=\min_{-\mu\pi\le\lambda_D t\le0}\tr N(\lambda_D t,\mu)
\]
is continuous and satisfies $m_{\mathrm{tr}}(\mu)<2$, with every minimizer in the interior. For $0<\mu<\mu'$, choose a minimizer on the slice at $\mu$. Its value of $\lambda_D t$ also belongs to $(-\mu'\pi,0)$. At this same value, Lemma~\ref{lem:monotone} gives
\[
m_{\mathrm{tr}}(\mu')\le\tr N(\lambda_D t,\mu')<\tr N(\lambda_D t,\mu)=m_{\mathrm{tr}}(\mu).
\]

For $0<\mu\le1/2$, one has $2k_0>1$, while by~\eqref{eq:trace} and~\eqref{eq:trKM} the subtracted term satisfies
\[
|\lambda_D|\frac{\sin t\,(1-e^{2(2\mu+\lambda_D)t})}{(e^{2\mu t}+1)e^{(\mu+\lambda_D)t}}
<|\sin t|e^{\mu t}|\lambda_D|e^{-|\lambda_D|t}
\le\frac{|\sin t|e^{\mu t}}{et}
<\frac{e^{\mu t-1}}{t}.
\]
Since $\pi<t<3\pi/2<5$ and the function $t\mapsto e^{t/2-1}/t$ is strictly increasing for $t>2$, it follows that
\[
\tr N>1-\frac{e^{\mu t-1}}{t}>1-\frac{e^{3/2}}{5}>0.
\]
Hence $m_{\mathrm{tr}}(\mu)>0$ for $0<\mu\le1/2$.

For $\mu=3/2$, consider the point of the surface with $\lambda_D t=-1$, which exists by Lemma~\ref{lem:contraction}. At this point $|\lambda_D|=1/t$, and rewriting $e^{3t-1}=x_0/y_0$ via~\eqref{eq:xy0} gives
\[
e^{3t}\bigl(\tfrac32\sin t-\cos t\bigr)=(e-1)e^{3t/2}-e\bigl(\cos t+\tfrac32\sin t\bigr).
\]
By~\eqref{eq:tDbounds}, $\frac32\sin t-\cos t>0$, so $\cos t+\frac32\sin t>2\cos t>-2$. Since $e^{3t/2}>e^{3\pi/2}>50$, it follows that
\[
\tfrac32\sin t-\cos t<\frac{2}{50}+\frac{6}{50^2}<\frac{1}{10}.
\]
The function $t\mapsto\frac32\sin t-\cos t$ is strictly decreasing on $(\pi,3\pi/2)$ and takes the value $\frac{\sqrt3}{2}-\frac34>1/10$ at $t=7\pi/6$. Therefore $t>7\pi/6$, so $-\sin t>1/2$ and $e^{3t/2-1}>e^4>50$.

Moreover, \eqref{eq:tDbounds} gives $t<\pi+\arctan(2/3)<4$. Since $\lambda_D t=-1$ and $e^{3t/2-1}>1$, the subtracted term $M$ in~\eqref{eq:trKM} satisfies
\[
\frac{\sin t\,(1-e^{6t-2})}{t(e^{3t}+1)e^{3t/2-1}}
\ge\frac{e^{3t/2-1}\sin t\,(1-e^{3t})}{t(e^{3t}+1)}
>\frac{25}{4}\left(1-\frac{2}{50^2}\right)>4.
\]
Since $2k_0<2$, this gives $\tr N<-2$ and consequently $m_{\mathrm{tr}}(3/2)<-2$.

By continuity and strict monotonicity of $m_{\mathrm{tr}}$, for each $j\in\{0,1,2\}$ there exists a unique $\mu_j\in(1/2,3/2)$ satisfying $m_{\mathrm{tr}}(\mu_j)=-j$, with $\mu_0<\mu_1<\mu_2$. Thus $m_{\mathrm{tr}}(\mu)>-j$ if and only if $\mu<\mu_j$. For $\mu>\mu_j$, the set of $\lambda\in(-\mu,0)$ satisfying $\tr N<-j$ is nonempty and open.

It remains to establish the connectedness and analyticity of the resonance curves. By Proposition~\ref{prop:surface} and Lemma~\ref{lem:contraction}, $(\lambda_D t,\mu)$ are analytic coordinates on the bifurcation surface. Fix $\lambda_D t<0$. As $\mu\downarrow-\lambda_D t/\pi$, the corresponding half-period tends to $\pi$ and hence $\tr N\to2$. As $\mu\to+\infty$, the bound~\eqref{eq:tDbounds} gives $t\to\pi$ and $e^{\mu t}\to+\infty$. Moreover, rewriting $e^{(2\mu+\lambda_D)t}=x_0/y_0$ via~\eqref{eq:xy0} gives
\[
\mu\sin t\,(1+e^{(2\mu+\lambda_D)t})=\cos t\,(e^{(2\mu+\lambda_D)t}-1)+e^{\mu t}(1-e^{\lambda_D t}),
\]
which yields $\mu\sin t\to-1$. Consequently, in~\eqref{eq:trKM},
\[
K\to1+e^{2\lambda_D t},\qquad M\sim\frac{e^{(\mu+\lambda_D)t}}{\pi\mu}\to+\infty.
\]
Since $\lambda_D t<0$, one has $\tr N\to-\infty$. By Lemma~\ref{lem:monotone} and the implicit function theorem, each level set $\{\tr N=-j\}$ is the graph of an analytic function $\mu=\mu^{(j)}(\lambda_D t)$ defined on $(-\infty,0)$. Its image under the inverse coordinate transformation is therefore a connected real-analytic curve in the $(\lambda,\mu)$-plane.
\end{proof}

The threshold $\mu_j$ marks the first contact of a slice with the level $-j$. Above it, the trace drops below that level in the interior and returns towards $2$ at both ends. Thus a slice can contain resonant and nonresonant points at the same expansion rate.

\begin{proposition}\label{cor:R0}
Fix $\mu>0$ and consider the slice $-\mu<\lambda<0$ of the bifurcation surface. The whole slice lies in $\mathcal R_0\subset\mathcal R$ if and only if $\mu<\mu_0$. For $j=0,1,2$, the slice meets the level $\tr N=-j$ if and only if $\mu\ge\mu_j$. These levels correspond to the $1\!:\!4$, $1\!:\!3$ and $1\!:\!2$ resonances of $F$, respectively. The eigenvalues of $N$ are nonreal throughout the slice if and only if $\mu<\mu_2$. For $\mu>\mu_2$ they are real and negative on a nonempty open subset.
\end{proposition}

\begin{proof}
Since $\tr N$ tends to $2$ at both endpoints of each slice, a resonance occurs if and only if the minimum of $\tr N$ reaches or falls below the corresponding value. Moreover, since $\det N=1$ and $\tr N<2$, the multipliers are nonreal for $\tr N>-2$ and real and negative for $\tr N<-2$. The conclusions follow from Theorem~\ref{thm:thresholds}.
\end{proof}

\begin{figure}[H]
\centering
\includegraphics[width=0.46\textwidth]{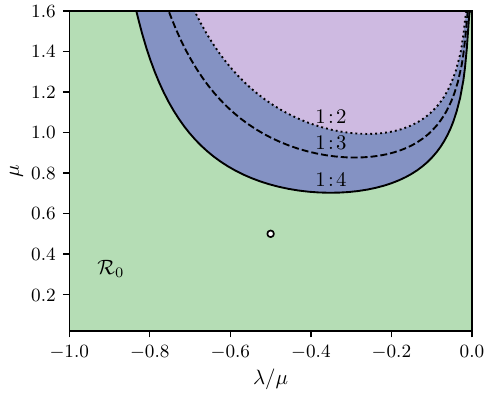}
\caption{Classification by the eigenvalues of $N$ on the bifurcation surface in the $(\lambda/\mu,\mu)$-plane. The regions $\mathcal R_0$ and $\mathcal R\setminus\mathcal R_0$ are shown in green and dark blue, respectively, and the region of real negative multipliers in purple. The minima of the $1\!:\!4$ (solid), $1\!:\!3$ (dashed) and $1\!:\!2$ (dotted) resonance curves occur at $\mu_0$, $\mu_1$ and $\mu_2$, respectively. The circle marks the parameter pair $(\lambda,\mu)=(-1/4,1/2)$.}
\label{fig:regions}
\end{figure}

The thresholds describe where a nonresonant bifurcation is possible. Its direction still depends on the nonlinear terms. Figure~\ref{fig:regions} illustrates the regions $\mathcal R_0$ and $\mathcal R$, together with the strong-resonance curves. The numerically computed thresholds are $\mu_0\approx0.7025$, $\mu_1\approx0.8763$ and $\mu_2\approx0.9928$.

\section{The first Lyapunov coefficient}\label{sec:lyapunov}

On the nonresonant part of the bifurcation surface, the linearized return is conjugate to a rotation. Determining whether the leading nonlinear radial term contracts or expands requires the sign of the first Lyapunov coefficient. The determinant used to locate the bifurcation measures area change at the fixed point. Its variation nearby also reveals the sign of the radial term. For fixed $\lambda,\mu$ and $t=\tau_X(y)$, write
\begin{equation}\label{eq:flightJ}
 J(t)=\log\det DF(x,y)=(\lambda+2\mu)t+\log\frac{y_0(t)}{x_0(t)}.
\end{equation}
Since $\det DF=-b(y)g'(y)$ is independent of $x$ and $H$, the same function $J$ describes the log determinant along the branch and the log Jacobian of nearby flights at fixed $H$. Thus $J'<0$ and $J''<0$ by~\eqref{eq:dlogdet} and~\eqref{eq:logconcave}.

A change of coordinates modifies the local area factor at both ends of a step. To leading order the return is a rotation, so averaging over the angle cancels the two coordinate contributions at quadratic order. This leaves the freedom to compute the area change in the coordinates where it is simplest.

\begin{lemma}[The quadratic term of the log Jacobian]\label{lem:jacobian}
Let $T(u,v)=(v,\Psi(u,v))$ be smooth with fixed point $(t,t)$, $\Psi_u=-1$ and $\Psi_v=2k$ there, where $k=\cos\theta$, $0<\theta<\pi$ and $k\notin\{0,-1/2\}$. Write $\mathcal J(u,v)$ for the log Jacobian of $T$ computed in any smooth local coordinates and expressed in $(u,v)$. Set
\[
 \mathcal D_k=\partial_{uu}+2k\partial_{uv}+\partial_{vv},\qquad
 m=\frac{\mathcal D_k\Psi}{2(1-k)}.
\]
In the eigenvector normalization $q=(1,e^{i\theta})^{\mathsf T}$, the first Lyapunov coefficient of $T$ satisfies
\begin{equation}\label{eq:meanJ}
 4\ell_T=\mathcal D_k\mathcal J+m(\mathcal J_u+\mathcal J_v),
\end{equation}
with all derivatives evaluated at $(t,t)$.
\end{lemma}

\begin{proof}
Put $\omega=e^{i\theta}$. In the Neimark--Sacker normal form~\cite{Kuznetsov2023},
\[
 R(\zeta)=\omega\zeta(1+d|\zeta|^2)+O(|\zeta|^4),\qquad \ell_T=\operatorname{Re}d.
\]
Let $P$ satisfy $T\circ P=P\circ R$, with $P(\zeta)=(t,t)^{\mathsf T}+q\zeta+\bar q\bar\zeta+O(|\zeta|^2)$. Denote the coefficient of $\zeta\bar\zeta$ by $[\,\cdot\,]_{11}$. Equivalently, it is the coefficient of $\rho^2$ in the angular mean on $|\zeta|=\rho$. Since $R(\zeta)=\omega\zeta+O(|\zeta|^3)$, every smooth scalar function $\nu$ satisfies
\[
 [\nu\circ R-\nu]_{11}=0.
\]
Under a change of coordinates the log Jacobian changes by such a difference. Let $C$ be the composition of $P$ with the local coordinate change used for $\mathcal J$. Then
\[
 \mathcal J\circ P=\log\det DR+\nu\circ R-\nu,\qquad \nu=\log|\det DC|.
\]
The real Jacobian $\det DR=|R_\zeta|^2-|R_{\bar\zeta}|^2$ equals $1+4\operatorname{Re}d\,|\zeta|^2+O(|\zeta|^3)$. Hence $[\mathcal J\circ P]_{11}=4\ell_T$.

The first component of $T\circ P=P\circ R$ gives $[P_1]_{11}=[P_2]_{11}$, say $m_*$. For any smooth $f$, Taylor expansion gives
\[
 [f\circ P]_{11}=\mathcal D_k f+m_*(f_u+f_v).
\]
The second component gives $m_*=\mathcal D_k\Psi+(2k-1)m_*$, so $m_*=m$. Taking $f=\mathcal J$ proves~\eqref{eq:meanJ}.
\end{proof}

The identity separates the effect of variations about the mean from that of a shift in the mean itself. The correction $m$ accounts for the latter. In the recurrence coordinates, $\mathcal J=\log(-\Psi_u)$. Thus, with $a_1=\Psi_{uu}$, $a_2=\Psi_{uv}$ and $a_3=\Psi_{vv}$ at the fixed point, \eqref{eq:meanJ} gives the general formula
\[
 4\ell_T=-\mathcal D_k\Psi_u-(a_1^2+2ka_1a_2+a_2^2)
          -\frac{(a_1+a_2)(a_1+2ka_2+a_3)}{2(1-k)}.
\]
In particular, $\Psi_{vvv}$ does not enter the coefficient. For the flight recurrence the switching plane provides coordinates in which $\mathcal J$ depends on a single variable, so the calculation of $\ell_T$ requires no third derivatives of $\Psi$.

Fix $(\lambda,\mu)\in\mathcal R$ and $H=H_D$. In the rest of this section put $t=t_D$ and $2k=\tr N=2\cos\theta$ with $0<\theta<\pi$. Let $u$ and $v$ be the preceding and current flight durations, respectively. The change of coordinates
\[
 C_0(u,v)=(x_0(u),y_0(v))
\]
is locally invertible since both derivatives are negative. In these coordinates~\eqref{eq:recurrence} describes two consecutive flight times. Indeed, $F\circ C_0=C_0\circ T$ with $T(u,v)=(v,\Psi(u,v))$, where
\begin{equation}\label{eq:times}
 y_0(\Psi(u,v))=H x_0(v)+e^{\lambda v}\bigl(Hy_0(v)-x_0(u)\bigr).
\end{equation}
At $(t,t)$ the determinant and trace give $\Psi_u=-1$ and $\Psi_v=2k$. In the switching-plane coordinates $\mathcal J(u,v)=J(v)$ by~\eqref{eq:flightJ}. The first contribution in~\eqref{eq:meanJ} is therefore $J''(t)<0$. The second is $mJ'(t)$. A shift towards shorter flights could offset the first contribution, so the sign of the mean shift $m$ is decisive.

\begin{proposition}\label{prop:sign}
Let $(\lambda,\mu)\in\mathcal R$ and $H=H_D$. The quadratic correction $m$ to the mean flight time in~\eqref{eq:times} is positive. For $F$ with eigenvector $q_F=(-g'(y_0),e^{i\theta})^{\mathsf T}$, the first Lyapunov coefficient satisfies
\begin{equation}\label{eq:lyapsign}
 \ell_1=\frac{J''(t_D)+mJ'(t_D)}{4y_0'(t_D)^2}<0.
\end{equation}
\end{proposition}

\begin{proof}
Applying Lemma~\ref{lem:jacobian} to $\mathcal J(u,v)=J(v)$ gives $4\ell_T=J''+mJ'$. Both derivatives are negative by~\eqref{eq:dlogdet} and~\eqref{eq:logconcave}. It remains to determine the sign of $m$.

With primes denoting time derivatives of $x_0$ and $y_0$ at $t=t_D$, differentiation of~\eqref{eq:times} in $u$ and $v$ gives
\[
 e^{\lambda t} x_0'=y_0',\qquad
 2ky_0'=H(x_0'+e^{\lambda t} y_0')+\lambda e^{\lambda t}(Hy_0-x_0).
\]
Since $\Psi_u^2+2k\Psi_u\Psi_v+\Psi_v^2=1$, applying $\mathcal D_k$ to the left-hand side gives $y_0''+2(1-k)y_0'm$. On the right-hand side the terms from differentiating the exponential reduce to
\[
 2\lambda e^{\lambda t}(Hy_0'-kx_0')+\lambda^2e^{\lambda t}(Hy_0-x_0)
 =\lambda H(e^{\lambda t}-e^{-\lambda t})y_0'
\]
by the first derivative identities. Consequently,
\begin{equation}\label{eq:meanflight}
 2(1-k)m=(H-e^{\lambda t})\frac{x_0''-e^{(\lambda+2\mu)t} y_0''}{y_0'}
               +\lambda H(e^{\lambda t}-e^{-\lambda t}),
\end{equation}
where the closing equation $H(x_0+e^{\lambda t} y_0)=y_0+e^{\lambda t} x_0$ gives
\[
 H-e^{\lambda t}=\frac{(1-e^{2\lambda t})y_0}{x_0+e^{\lambda t} y_0}>0,\qquad
 1-He^{\lambda t}=\frac{x_0}{y_0}(H-e^{\lambda t})
\]
and $\det N=1$ gives $x_0/y_0=e^{(\lambda+2\mu)t}$.

Differentiating~\eqref{eq:xy0_linear} and subtracting $x_0/y_0$ times the second identity from the first cancels the terms containing $1/\sin^2 t$. Since $e^{\lambda t} x_0'=y_0'$, this gives
\[
 \frac{x_0''-(x_0/y_0)y_0''}{y_0'}
 =\mu\left(\frac{x_0}{y_0}+e^{-\lambda t}\right)
 +\cot t\left(\frac{x_0}{y_0}-e^{-\lambda t}\right)>0.
\]
Indeed, $e^{(\lambda+\mu)t}>1$ gives $x_0/y_0>e^{-\lambda t}$, and $\cot t>\mu$ by~\eqref{eq:tDbounds}. The second term in~\eqref{eq:meanflight} is also positive since $\lambda<0$ and $0<e^{\lambda t}<1$. Thus $m>0$ and $\ell_T<0$.

Since $DC_0(t,t)q=y_0'(t)q_F$, rescaling the complex coordinate by $y_0'(t)$ divides $\ell_T$ by $y_0'(t)^2$, giving~\eqref{eq:lyapsign}.
\end{proof}

Longer flights reduce the area factor, so the shift in the mean reinforces the loss due to concavity. The resulting sign is independent of the eigenvector length. For a unit eigenvector of $N$ the coefficient is $\ell_1/(1+g'(y_0)^2)$. At the $1\!:\!4$ resonance the quadratic terms can still be removed, and the additional cubic term $c_2\bar\zeta^3$ in the normal form does not contribute to $[\log\det DR]_{11}$. Thus~\eqref{eq:lyapsign} still gives the negative real part of the radial cubic coefficient in the same normalization. That resonant term nevertheless precludes applying the nonresonant theorem at $1\!:\!4$, whereas at $1\!:\!3$ a quadratic resonance already intervenes.

Beyond $H_D$, the linear expansion near the fixed point is opposed by the negative cubic radial term. Their balance gives the amplitude of the emerging invariant curve.

\section{The attracting torus}\label{sec:torus}

For $(\lambda,\mu)\in\mathcal R$, Propositions~\ref{prop:surface}, \ref{prop:trace} and~\ref{prop:sign} verify the hypotheses of the Neimark--Sacker theorem~\cite{Kuznetsov2023}. For $H$ just above $H_D$, an attracting invariant curve surrounds the fixed point $p^*$ of $F$. The remaining question is how the flights from this curve fit together across $\Sigma$.

For smooth vector fields, normal hyperbolicity provides a framework for lifting invariant curves of return maps to tori~\cite{NovaesPereira2025}. Here the flights from the curve and its symmetric image form two annuli. Joining them requires control of the flight endpoints and of the continuation across their common boundary. Even when every contact is a crossing, the tangent planes of the two annuli need not agree there.

\subsection{The invariant curve of the reduced map}
An invariant curve of $F$ describes a family of crossing trajectories only if its points and their images remain in the crossing quadrant. To prove attraction in space, the same control is needed for nearby departures. Radial bounds give this control and isolate the cycle. The $C^2$ regularity of the curve will also allow the use of Denjoy's theorem for irrational rotation numbers.

\begin{lemma}\label{lem:normal}
Let $(\lambda,\mu)\in\mathcal R$. There exist $H_D^+\in(H_D,H_\infty)$, $\varepsilon_0>0$, $m_0>0$ and a complex coordinate $\zeta$, depending smoothly on $(x,y,H)$ near $(p_0(t_D),H_D)$ and vanishing at $p^*$, in which $F$ takes the form
\[
\zeta\mapsto e^{i\theta(H)}\zeta\bigl(1+\beta(H)+d(H)|\zeta|^2\bigr)+O(|\zeta|^4),
\]
where $(1+\beta(H))e^{\pm i\theta(H)}$ are the eigenvalues of $N$, so that $\beta(H)=\sqrt{\det N}-1$ and $\theta(H_D)=\theta_0\in(0,\pi)$. The cubic coefficient satisfies $\operatorname{Re}d(H_D)<0$. For every $H\in(H_D,H_D^+)$, the following hold.
\begin{enumerate}
\item[(a)] The disk $U_H=\{|\zeta|<\varepsilon_0\}$ is contained in $\Sigma^{\mathrm{c}}_+$ and satisfies $F(U_H)\subset U_H$.
\item[(b)] An invariant Jordan curve $\mathcal K_H\subset U_H$ is the graph $|\zeta|=\Psi_H(\arg\zeta)$ of a positive continuous function. Every orbit from $U_H\setminus\{p^*\}$ has its $\omega$-limit set in $\mathcal K_H$.
\item[(c)] Every nonempty compact set $K\subset\overline{U_H}$ satisfying $F(K)=K$ obeys
\[
\max_K|\zeta|\le\sqrt{\beta/m_0}.
\]
\item[(d)] The graph function $\Psi_H$ is of class $C^2$.
\end{enumerate}
Moreover, $\gamma_H$ is a limit cycle for $H$ in a two-sided neighborhood of $H_D$.
\end{lemma}

\begin{proof}
The fixed point depends analytically on $H$ by~\eqref{eq:dlogdet}. At $H_D$, Proposition~\ref{prop:surface} gives $\beta=0$ and $\beta'>0$, while $\mathcal R$ excludes the resonances $e^{ij\theta_0}=1$ for $1\le j\le4$. By Lemma~\ref{lem:flight} and~\eqref{eq:F}, the reduced map is analytic near the fixed point. In the parameter-dependent Neimark--Sacker normal form~\cite{Kuznetsov2023}, the changes through degree three are polynomial in the state variables with smooth parameter dependence, since the denominators for the terms being removed stay nonzero. With the normalization of Proposition~\ref{prop:sign}, $d_r=\operatorname{Re}d(H)$ satisfies $d_r(H_D)=\ell_1<0$.

Write $\zeta=\rho e^{i\varphi}$ and denote the image coordinates by $(\rho',\varphi')$. Uniformly near $H_D$,
\[
 \rho'=\rho(1+\beta+d_r\rho^2+O(\rho^3)),\qquad
 \varphi'=\varphi+\theta(H)+\frac{\operatorname{Im}d(H)}{1+\beta}\rho^2+O(\rho^3).
\]
Both $O(\rho^3)$ terms are $\rho^3$ times smooth functions of $(\rho,\varphi,H)$ that are periodic in $\varphi$. Choose $m_0>0$ and $\varepsilon_0>0$ so that $\overline{U_H}\subset\Sigma^{\mathrm{c}}_+$ and
\[
 \rho'\le G_\beta(\rho)=\rho(1+\beta-m_0\rho^2),\qquad 0\le\rho\le\varepsilon_0,
\]
with $G_\beta$ and the radial map at every fixed angle strictly increasing. Shrinking the parameter interval gives $\beta<m_0\varepsilon_0^2$. Hence $G_\beta(\varepsilon_0)<\varepsilon_0$, proving~(a). For $F(K)=K$, the maximum radius $R_K$ satisfies $R_K\le G_\beta(R_K)$, which gives~(c).

For $\beta>0$, the leading radial balance $\beta+d_r\rho^2=0$ occurs at $\rho_0=\sqrt{\beta/|d_r|}$. Measure deviations by $\rho=\rho_0(1+\beta^{1/4}u)$. On $|u|\le1$ the rescaled map $(u,\varphi)\mapsto(P,Q)$ satisfies
\[
 P=(1-2\beta)u+O_{C^3}(\beta^{5/4}),\qquad
 Q=\varphi+\theta(H)+\frac{\operatorname{Im}d(H)}{1+\beta}\rho_0^2+O_{C^3}(\beta^{5/4}).
\]
Here the bounds include all derivatives through order three in $(u,\varphi)$. Indeed, $\beta+d_r\rho^2=\beta[1-(1+\beta^{1/4}u)^2]$, and the radial remainder after rescaling is $O(\rho_0^3/\beta^{1/4})$. Thus the annulus maps strictly into its interior.

Every orbit in $U_H\setminus\{p^*\}$ reaches this annulus. For $0<\rho\le2\rho_0$ on either side of the annulus, $|\beta+d_r\rho^2|\ge\beta^{5/4}$ dominates the $O(\beta^{3/2})$ remainder. For $\rho\ge2\rho_0$ one has $\beta+d_r\rho^2\le-3|d_r|\rho^2/4$. Thus the radius increases below the annulus and decreases above it. Monotonicity at fixed angle prevents an iterate from crossing the entire annulus in one step. An orbit remaining on either side would have a positive limiting radius, contradicting the strict radial drift, uniform in the angle there.

Consider the complete space of $2\pi$-periodic $1$-Lipschitz graphs $\psi$ with values in $[-1,1]$, with the uniform metric. The lift $q_\psi(\varphi)=Q(\psi(\varphi),\varphi)$ has degree one and difference quotients $1+O(\beta^{5/4})$. Hence the image graph is defined by
\[
 (\mathcal G\psi)\circ q_\psi=P(\psi(\cdot),\cdot).
\]
Its Lipschitz constant is at most $1-2\beta+O(\beta^{5/4})<1$. Comparing $(u,\varphi)$ with $(\psi(\varphi),\varphi)$ gives
\[
 |P(u,\varphi)-(\mathcal G\psi)(Q(u,\varphi))|
 \le(\|P_u\|_\infty+\|Q_u\|_\infty)|u-\psi(\varphi)|
 \le(1-\beta)|u-\psi(\varphi)|.
\]
Taking $u=\tilde\psi(\varphi)$ and using surjectivity of $q_{\tilde\psi}$ proves contraction of $\mathcal G$. Taking $\psi$ to be its fixed point proves attraction throughout the annulus, hence~(b).

For~(d), iterate $\mathcal G$ from $\psi_0=0$ and put $q_n=q_{\psi_n}$. If $\psi_n$ is smooth, then $q_n$ has a smooth inverse since $q_n'=1+O(\beta^{5/4})>0$. The graph identity therefore gives smoothness of $\psi_{n+1}$ by induction. For $j=2,3$, differentiating the graph identity $j$ times and collecting the highest derivatives gives
\[
 (\psi_{n+1}^{(j)}\circ q_n)(q_n')^j
 =\bigl(P_u-(\psi_{n+1}'\circ q_n)Q_u\bigr)\psi_n^{(j)}+R_{j,n},
\]
where the partial derivatives are evaluated on $\psi_n$. The remainder involves only derivatives of the two graphs of order less than $j$ and derivatives of $P,Q$ through order $j$. After division by $(q_n')^j$, the coefficient of $\psi_n^{(j)}$ is $1-2\beta+O(\beta^{5/4})$ uniformly in $n$. For each fixed small $\beta>0$, the bound on the first derivatives thus gives a uniform bound on the second derivatives and then on the third. By Arzel\`a--Ascoli a subsequence converges in $C^2$. Its uniform limit is the unique fixed graph.

Finally, for $\beta\le0$ the strict radial decrease excludes all nonzero periodic points in $U_H$. For $\beta>0$, part~(b) places every nonzero periodic point in $U_H$ on $\mathcal K_H$. Thus $p^*$ is isolated among periodic points of $F^2$ throughout a two-sided neighborhood of $H_D$. The crossing orbit is therefore a limit cycle.
\end{proof}

The curve has radial size of order $\sqrt\beta$ and attracts iterates from both sides within the crossing quadrant. Its invariance determines where the flights end. To recover an embedded surface, the interiors of distinct flights must also remain disjoint.

\subsection{From the invariant disk to the torus}
The invariant curve gives the boundary of a disk on the section. Following the entire disk locates the repelling cycle relative to the torus, while following its boundary constructs the torus itself. Since flight times vary across the disk, parametrize each $X$-flight by the fraction of its duration elapsed since departure. Write
\[
L(a,\varsigma)=\varphi_X(\varsigma\tau_X(y),a),\qquad a=(x,y),\quad y\ge0,\quad \varsigma\in[0,1].
\]
Then $L(a,0)=a$ and $L(a,1)=S(F(a))$.

\begin{lemma}\label{lem:disk}
Let $(\lambda,\mu)\in\mathcal R$ and $H\in(H_D,H_D^+)$. The invariant curve $\mathcal K_H$ is a Jordan curve bounding a closed disk $D_H\subset U_H$ with $p^*\in\operatorname{int}D_H$. The restrictions of $F$ to $\mathcal K_H$ and $D_H$ are homeomorphisms onto themselves, and $D_H\cap S(D_H)=\varnothing$.

The map $L$ is continuous on $\{y\ge0\}\times[0,1]$ and analytic on $\{y>0\}\times[0,1]$. Its restriction to $D_H\times[0,1]$ is an embedding. Moreover, the sets
\[
A_X=L(\mathcal K_H\times[0,1]),\qquad A_Y=S(A_X)
\]
are embedded closed annuli whose interiors lie in $\{z>0\}$ and $\{z<0\}$, respectively, and
\[
\partial A_X=\partial A_Y=A_X\cap A_Y=\mathcal K_H\cup S(\mathcal K_H),
\]
where $\partial A_X$ and $\partial A_Y$ denote their boundaries as topological manifolds.
\end{lemma}

\begin{proof}
The positive polar graph bounds a closed disk $D_H\subset U_H$ with $p^*$ in its interior. By Lemma~\ref{lem:Finj}, $F$ is a homeomorphism onto its image on a neighborhood of $D_H$. Since $F(\mathcal K_H)=\mathcal K_H$, the image of $\operatorname{int}D_H$ is an open connected set containing $p^*$ with boundary $\mathcal K_H$. By the Jordan curve theorem it equals $\operatorname{int}D_H$. Taking closures gives $F(D_H)=D_H$. The disks $D_H$ and $S(D_H)$ lie in opposite crossing quadrants.

The regularity of $L$ follows from Lemma~\ref{lem:flight}. At an interior point of a flight the first backward hit of $\Sigma$ determines the initial point and the elapsed time. At the ends, $L(a,0)=a$ and $L(a,1)=S(F(a))$ parametrize the two disjoint disks homeomorphically. Thus $L$ is a continuous injection on the compact cylinder $D_H\times[0,1]$ and hence an embedding. Its restriction to the lateral boundary gives $A_X$, and symmetry gives $A_Y$ with the same boundary and interior in the opposite half-space.
\end{proof}

The two annuli now have the same boundary. The remaining identification records which point of the first curve is reached after both flights. Making the same identification for the whole disk will locate the repelling cycle relative to the torus.

\begin{proof}[Proof of Theorem~\ref{thm:main}]
At $H_D$ the discriminant $(\tr N)^2-4\det N$ is negative. Hence near $H_D$ the multipliers of $F$ have modulus $\sqrt{\det N}$, and those of $F^2$ have modulus $\det N$. Proposition~\ref{prop:surface} gives the transversal crossing. By Proposition~\ref{prop:sign} the bifurcation is supercritical.

Take $H_D^+\in(H_D,H_\infty)$ as in Lemma~\ref{lem:normal} and fix $H\in(H_D,H_D^+)$. Then $\det N>1$ and the cycle is hyperbolic and repelling. By Lemmas~\ref{lem:normal} and~\ref{lem:disk}, $\mathcal K_H$ surrounds $p^*$ and has maximal radius at most $\sqrt{\beta/m_0}$ in the normal-form coordinate. Since $p^*\to p_0(t_D)$ and this coordinate depends smoothly on $H$, the curve shrinks to $p_0(t_D)$. The same lemmas give attraction in $U_H\setminus\{p^*\}$ and $\Pi_X(U_H)=S(F(U_H))\subset\Sigma^{\mathrm{c}}_-$. Thus every subsequent flight from $U_H$ or $S(U_H)$ ends at a crossing. This proves~(1) and~(2).

For~(3), follow each point of the disk through two successive flights. Define
\[
 \iota(a,\varsigma)=
 \begin{cases}
 L(a,\varsigma),&0\le\varsigma\le1,\\
 S(L(F(a),\varsigma-1)),&1\le\varsigma\le2,
 \end{cases}
 \qquad a\in D_H.
\]
The two expressions agree at $\varsigma=1$ and $\iota(a,2)=F^2(a)$. By Lemma~\ref{lem:disk}, the only identifications are $(a,2)\sim(F^2(a),0)$. Compactness therefore identifies the mapping torus of $F^2|_{D_H}$ homeomorphically with
\[
 \mathcal S_H=\iota(D_H\times[0,2]).
\]
Its boundary is the mapping torus of $h=F^2|_{\mathcal K_H}$. Since $h$ is the square of a circle homeomorphism, it preserves orientation and is isotopic to the identity. Thus the boundary $\T_H=A_X\cup A_Y$ is homeomorphic to $S^1\times S^1$. The intersection of the torus with $\Sigma$ is $\mathcal K_H\cup S(\mathcal K_H)$. The invertibility of $h$ and uniqueness of crossing continuation give invariance in both time directions.

The half-turn $S$ exchanges the two annuli and acts freely, since $\Fix(S)$ misses the crossing region. Moreover, $S(a)=\iota(F^{-1}(a),1)$ for $a\in\mathcal K_H$. Equivariance therefore gives the stated action on trajectories.

For an open set $B\subset U_H$, put
\[
 \mathcal O(B)=L(B\times[0,1])\cup S(L(B\times[0,1])).
\]
Transversality makes $L$ a local diffeomorphism along the interiors of the flights. At $a\in B\cap F(B)$, the outgoing $X$-flights from $B$ and incoming $Y$-flights ending in $F(B)$ give flow boxes on opposite sides of $\Sigma$. As $F(B)$ is open, these boxes cover a neighborhood of $a$, and symmetry gives the same conclusion at $S(a)$.

Apply this observation first to $B=\operatorname{int}D_H$. Since $F(B)=B$, the set $\mathcal S_H\setminus\T_H=\mathcal O(B)$ is open in $\R^3$. It is connected as the image of $B\times[0,2]$ under $\iota$, bounded and relatively closed in $\R^3\setminus\T_H$ by compactness of $\mathcal S_H$. Hence it is a bounded component of the complement, containing the cycle $\iota(\{p^*\}\times[0,2])$.

Now take $B=U_H$. Since $D_H=F(D_H)\subset U_H\cap F(U_H)$, the same observation gives $\mathcal S_H\subset\operatorname{int}\mathcal O(U_H)$. Positive invariance of $U_H$ gives positive invariance of $\mathcal O(U_H)$. Every point of this set reaches $U_H$ in at most two flights. With the exception of initial conditions on the cycle, the resulting point $a_0$ differs from $p^*$ by uniqueness of backward continuation along crossings.

The subsequent flights are $L(F^n(a_0),\cdot)$ for even $n$ and $S(L(F^n(a_0),\cdot))$ for odd $n$. By Lemma~\ref{lem:normal}(b) and compactness of $\overline{U_H}$, $\operatorname{dist}(F^n(a_0),\mathcal K_H)\to0$. Uniform continuity of $L$ on $\overline{U_H}\times[0,1]$ gives
\[
 \sup_{0\le\varsigma\le1}\operatorname{dist}\bigl(L(F^n(a_0),\varsigma),A_X\bigr)\longrightarrow0.
\]
Symmetry gives the corresponding estimate for $A_Y$. All contacts are crossings and each full flight lasts more than $\pi$. The trajectory is therefore defined for all positive times, approaches $\T_H$ and has its $\omega$-limit set contained in $\T_H$.
\end{proof}

The construction separates two aspects of the motion. Attraction to the torus follows from the approach to $\mathcal K_H$ on the section. Motion along the torus depends on how the two flights carry one point of $\mathcal K_H$ to the next.

\subsection{The return to the invariant curve}
The curve $\mathcal K_H$ is a global section for the flow on $\T_H$. Returning to it takes two flights, so the angular advance is governed by $F^2$. The intermediate step under $F$ retains the information needed to detect symmetry.

\begin{proposition}[Dynamics on the invariant torus]\label{cor:torus_dynamics}
Let $(\lambda,\mu)\in\mathcal R$ and $H_D<H<H_D^+$ as in Theorem~\ref{thm:main}. The flow on $\T_H$ is the suspension of the orientation-preserving $C^2$ circle diffeomorphism $h=F^2|_{\mathcal K_H}$ with roof $T_{\mathrm{ret}}(a)=\tau_X(y)+\tau_X(y_1)$ for $a=(x,y)$ and $F(a)=(x_1,y_1)$. In the orientation of $\arg\zeta$, the rotation numbers in $\R/\mathbb Z$ satisfy
\[
\operatorname{rot}(h)=2\operatorname{rot}(F|_{\mathcal K_H}),
\qquad
\operatorname{rot}(h)\longrightarrow\theta_0/\pi\quad\text{as }H\downarrow H_D.
\]
Here $\theta_0=\theta(H_D)\in(0,\pi)$. If $\operatorname{rot}(h)$ is irrational, every forward trajectory on $\T_H$ is dense in $\T_H$.

For $\operatorname{rot}(h)=p/q$ in lowest terms, $\T_H$ contains a crossing periodic orbit. Every such orbit meets $\Sigma$ in $2q$ distinct points per least period. The least period of an upward crossing under $F$ is either $q$ or $2q$. In the first case $q$ is odd and the orbit is symmetric. In the second, the orbit belongs to a disjoint pair exchanged by $S$.
\end{proposition}

\begin{proof}
In the two-flight parametrization $\iota(a,\varsigma)$ constructed in the proof of Theorem~\ref{thm:main}, the elapsed time is
\[
t=
\begin{cases}
\varsigma\tau_X(y), & 0\le\varsigma\le1,\\
\tau_X(y)+(\varsigma-1)\tau_X(y_1), & 1\le\varsigma\le2.
\end{cases}
\]
The second flight time follows from equivariance. Thus the endpoint identification at $\varsigma=2$ becomes $(a,T_{\mathrm{ret}}(a))\sim(h(a),0)$ in physical time. Lemma~\ref{lem:normal}(d) gives a $C^2$ embedded curve. By Lemmas~\ref{lem:Finj} and~\ref{lem:disk}, $F$ preserves the orientation of the invariant disk $D_H$. Hence $F|_{\mathcal K_H}$ preserves the boundary orientation and is a $C^2$ diffeomorphism, as is its square $h$.

The rotation number doubles under squaring. By Lemma~\ref{lem:normal}(c) and the normal form, the lift of $F|_{\mathcal K_H}$ given by the angular coordinate has displacement $\theta(H)+O(\beta)$ uniformly. Summing these increments over $k$ iterates and dividing by $2\pi k$ gives $\theta(H)/(2\pi)+O(\beta)$ for the rotation number of this lift. Its limit gives the stated limit for $\operatorname{rot}(h)$.

If $\operatorname{rot}(h)=p/q$ in lowest terms, Poincar\'e's periodic-point criterion~\cite{BrinStuck2002} yields a periodic point of $h$ and assigns least period $q$ to every such point. Each periodic trajectory on $\T_H$ meets the global section $\mathcal K_H$ in one such $q$-cycle. Its $q$ distinct points have $q$ distinct images under the injective map $S\circ F$ in the disjoint curve $S(\mathcal K_H)$.

Let $a$ be a point of this $q$-cycle and let $n$ be its least period under $F$. Since $h=F^2|_{\mathcal K_H}$, its least period under $h$ is $q=n/\gcd(n,2)$. By Theorem~\ref{thm:main}, $S$ sends the trajectory through $a$ to the one through $F^{-1}(a)$. The two coincide if and only if $F^{-1}(a)=F^{2j}(a)$ for some integer $j$, or equivalently if $n$ divides $2j+1$. This is possible if and only if $n$ is odd. For even $n$ the two trajectories are distinct and hence disjoint by uniqueness at crossings.

For irrational rotation number, Denjoy's theorem~\cite{BrinStuck2002} gives density of every forward orbit of $h$. The positive minimum of the roof prevents accumulation of return times, and its continuity gives density of each corresponding suspended trajectory.
\end{proof}

The denominator of a rational rotation number counts upward crossings, while the reduced period determines how symmetry acts. In the $(x,y)$-plane, increasing $\arg\zeta$ corresponds to clockwise rotation around $p^*$. The variation of the limiting angle relates both periodic and dense motion to the bifurcation parameters.

\begin{remark}[Rotation numbers near the bifurcation surface]\label{rem:rotation}
Both rational and irrational rotation numbers occur arbitrarily close to every point of the surface over $\mathcal R$ when the parameters vary. Indeed, fix $\lambda_D t$ in the coordinates of Lemma~\ref{lem:contraction} and take a short closed interval of $\mu$ about the given point within $\mathcal R$. Since $2\cos\theta_0=\tr N$, Lemma~\ref{lem:monotone} gives distinct limiting angles at the endpoints.

By Proposition~\ref{prop:surface}, $\beta$ is a local parameter transverse to the surface. On a sufficiently short interval the normal form can be chosen smoothly in all parameters. The nonresonance denominators and $|d_r|$ are bounded away from zero there. Hence the estimates of Lemma~\ref{lem:normal} hold uniformly for all sufficiently small $\beta>0$. At each fixed such $\beta$ the graph transforms have common contraction factor $1-\beta$ and depend continuously on $\mu$ in the uniform metric, since the angular maps have uniformly Lipschitz inverses. Their fixed graphs and the resulting angular lifts of $h$ therefore vary continuously.

The rotation number of a lift in turns differs from its mean displacement over $k$ iterates at any point by at most $1/k$. Indeed, monotonicity and periodicity imply that the extreme displacements of the $k$th iterate differ by at most one turn. Summing over successive blocks of $k$ iterates shows that these extremes bound $k$ times the rotation number. Thus the rotation number varies continuously. Its endpoint values tend to distinct numbers in $(0,1)$ as $\beta\downarrow0$, so the intermediate value theorem gives both kinds of rotation number.

At fixed $(\lambda,\mu)$ the angular expansion in Lemma~\ref{lem:normal} gives a different test. On the invariant graph, $\rho^2=-\beta/d_r+O(\beta^{5/4})$. Averaging the angular increments of two flights gives, for the lift near $\theta_0/\pi$,
\[
 \operatorname{rot}(h)=\frac{\theta_0}{\pi}+
 \frac{H-H_D}{\pi}\left(\theta'(H_D)-
 \beta'(H_D)\frac{\operatorname{Im}d(H_D)}{\operatorname{Re}d(H_D)}\right)
 +o(H-H_D).
\]
On each compact subinterval $I\subset(H_D,H_D^+)$, the graph transforms share the contraction factor $1-\min_{H\in I}\beta(H)<1$. The same continuity argument therefore applies as $H$ varies. If the coefficient of $H-H_D$ is nonzero, both kinds of rotation number occur arbitrarily close to $H_D$ on that slice.
\end{remark}

\subsection{The tangent planes along the crossing curves}
Since $\mathcal K_H$ is of class $C^2$, each flight annulus is also of class $C^2$ up to its boundary. At $a\in\mathcal K_H$, the field $X(a)$ is transverse to $\Sigma$, so it is independent of the tangent to $\mathcal K_H$. For each $\varsigma\in[0,1]$, the differential of the flow at fixed time $\varsigma\tau_X(y)$ transports these independent directions and maps $X(a)$ to $X(L(a,\varsigma))$. Differentiating the flight time in $L$ adds a multiple of that field direction, while the derivative in the flight parameter is a nonzero multiple of it. Thus the flight parametrization is a $C^2$ immersion up to the boundary, and the same holds for the $Y$-flights by equivariance.

The return determines how trajectories move on the torus, but it does not record the angle at which they cross $\Sigma$. Along each common boundary the annuli share the tangent to the intersection curve. Their tangent planes agree if and only if the two flight directions lie in a common plane with that tangent.

\begin{proposition}[Corners of the flight annuli]\label{cor:corner}
Let $(\lambda,\mu)\in\mathcal R$ and $H\in(H_D,H_D^+)$. For every $\kappa\in\R$, the two flight annuli of $Z_\kappa$ meet with a corner along a nonempty open arc of each of the curves $\mathcal K_H$ and $S(\mathcal K_H)$. If $\kappa\ge-2\mu$, a corner occurs at every point of $\mathcal K_H$ of maximal ordinate.
\end{proposition}

\begin{proof}
By Proposition~\ref{prop:canonical_form}, the shear fixes both curves and acts affinely on each annulus. Thus the annuli remain $C^2$ up to their common boundary. At $p\in\mathcal K_H$ their tangent planes are spanned by $T_p\mathcal K_H$ and the respective flight directions $X_\kappa(p)$ and $Y_\kappa(p)$. On $\Sigma^{\mathrm{c}}_+$, the normal components of $X_\kappa$ and $Y_\kappa$ are $y$ and $x$, so $X_\kappa(x,y,0)/y-Y_\kappa(x,y,0)/x$ is tangent to $\Sigma$. Scaling this difference by $(x+y)^{-1}$ cancels the $\lambda$-, $\mu$- and $\kappa$-dependent homogeneous terms in its planar divergence. Accordingly, set
\[
 V(x,y)=\frac{1}{x+y}\left(\frac{X_\kappa(x,y,0)}{y}-\frac{Y_\kappa(x,y,0)}{x}\right).
\]
At $p\in\mathcal K_H$, the two tangent planes agree if and only if $V(p)\in T_p\mathcal K_H$, since the two normalized flight directions have the same normal component. Identifying $V$ with its planar components, \eqref{eq:residual_normal_form} gives
\[
 (x+y)V=\left(\lambda\frac{x}{y}-(2\mu+\kappa)+\frac{H}{y}+\frac1x,\quad
 2\mu+\kappa-\lambda\frac{y}{x}+\frac1y+\frac{H}{x}\right).
\]
Consequently,
\[
 \operatorname{div}_{\Sigma} V
 =-\frac{1}{x+y}\left(\frac1{x^2}+\frac1{y^2}+\frac{1+H}{xy}\right)<0.
\]
By Lemma~\ref{lem:disk}, the entire disk $D_H$ lies in $\Sigma^{\mathrm{c}}_+$. The planar divergence theorem, with $n$ the outward unit normal in $\Sigma$, yields
\[
 \int_{\mathcal K_H} V\cdot n\dd s
 =\int_{D_H}\operatorname{div}_{\Sigma}V\dd x\dd y<0.
\]
Thus $V\cdot n$ is nonzero on an open arc of $\mathcal K_H$. The tangent planes are distinct along this arc and, by symmetry, along its image under $S$.

At a point $p=(x,y,0)$ of maximal ordinate, $T_p\mathcal K_H$ is spanned by $e_1=(1,0,0)$. For $\kappa\ge-2\mu$,
\[
 \det(e_1,X_\kappa(p),Y_\kappa(p))=x+Hy+(2\mu+\kappa)xy-\lambda y^2>0,
\]
so the two planes are distinct at every such point.
\end{proof}

The negative flux of $V$ through the intersection curve prevents the tangent planes from agreeing everywhere, for any shear. A $C^2$ invariant curve on the section thereby gives a torus with corners in the flow.

\subsection{Crossing dynamics in the equivariant class}
The annuli have been constructed for the representative $Z_0$, and their corner property holds for every residual shear. Reversing the common normalization now transports these conclusions to the original class.

\begin{proposition}\label{cor:class}
Let $Z\in\CLequi$ have normalized parameters $\lambda<0<\mu$, $H$ and $\kappa$ as in Proposition~\ref{prop:canonical_form}. For bifurcations vary only $H$, keeping the normalization fixed. Theorems~\ref{thm:crossing}--\ref{thm:main} and Propositions~\ref{cor:R0} and~\ref{cor:torus_dynamics} hold for $Z$ under the inverse normalization.

The reduced returns are affinely conjugate on $\Sigma$. The inverse normalization transports $\mathcal K_H$, $\gamma_H$ and $\T_H$, preserves rotation numbers in the transported orientation and rescales periods and the suspension roof by the positive time factor. Proposition~\ref{cor:corner} holds on the corresponding arcs, with maximal ordinate measured in normalized coordinates.
\end{proposition}

\begin{proof}
By Proposition~\ref{prop:canonical_form}, the reduction from $Z$ to $Z_0$ preserves crossing trajectories up to a positive constant rescaling of time. Since the global affine transformation commutes with $S$ and the piecewise shear $T^\kappa$ fixes $\Sigma$ pointwise, the reduced map of $Z$ is affinely conjugate to $F$. The conclusions concerning periodic orbits, bifurcations, invariant curves and invariant tori therefore follow from this conjugacy and the orbital equivalence between the crossing dynamics of $Z$ and $Z_0$.

Let $C_\Sigma$ be the restriction of the reduction to $\Sigma$, and let $c_t>0$ convert normalized durations to the original time of $Z$. The return on $C_\Sigma^{-1}(\mathcal K_H)$ is $C_\Sigma^{-1}\circ h\circ C_\Sigma$, with roof $c_t\,T_{\mathrm{ret}}\circ C_\Sigma$. The affine conjugacy gives the same rotation number when the orientation is pulled back by $C_\Sigma$. The inverse reduction carries periodic and dense trajectories on $\T_H$ to periodic and dense trajectories on the corresponding torus of $Z$, preserving the number of points in which a periodic orbit meets $\Sigma$.

Finally, the global affine change taking $Z$ to $Z_\kappa$ preserves distinct tangent planes. Applying Proposition~\ref{cor:corner} before removing the shear gives the last assertion.
\end{proof}

In a family with simultaneously varying parameters, the relevant condition is transversality to the bifurcation surface.

\begin{remark}[Transverse families]\label{rem:transverse}
Let $Z_s$ be a smooth family in $\CLequi$ with normalized parameters $\lambda(s),\mu(s),H(s),\kappa(s)$. Suppose $(\lambda(0),\mu(0))\in\mathcal R$ and
\[
 \Delta(s)=H(s)-H_D(\lambda(s),\mu(s)),\qquad
 \Delta(0)=0,\qquad \Delta'(0)\ne0.
\]
The normalization in Proposition~\ref{prop:canonical_form} varies smoothly near $s=0$ because the fold lines remain transverse, the eigenvalues are simple and the scaling factors are positive. Along the fixed-point branch, $\beta=\sqrt{\det N}-1$ vanishes identically on $H=H_D(\lambda,\mu)$. Differentiating this identity gives
\[
 \left.\frac{d}{ds}\beta(\lambda(s),\mu(s),H(s))\right|_{s=0}
 =\partial_H\beta\big|_{s=0}\,\Delta'(0)\ne0
\]
by Proposition~\ref{prop:surface}. The first Lyapunov coefficient at the crossing is negative by Proposition~\ref{prop:sign}. Thus the reduced map undergoes a supercritical Neimark--Sacker bifurcation. The estimates of Lemma~\ref{lem:normal} hold uniformly near $(\lambda(0),\mu(0))$ for sufficiently small $\beta>0$, as in Remark~\ref{rem:rotation}. The construction of Theorem~\ref{thm:main} therefore gives the attracting torus for small $s$ on the side $\Delta(s)>0$ in the normal form. Proposition~\ref{cor:class} transports this torus to $Z_s$ through the inverse normalization at each $s$.
\end{remark}

Time reversal exchanges expansion and contraction and extends the crossing construction to the case $\tilde\mu<0<\tilde\lambda$.

\begin{remark}[Time-reversal duality]\label{rem:dual}
Consider $\tilde Z\in\CLequi$ with normalized parameters $(\tilde\lambda,\tilde\mu,H,\tilde\kappa)$ satisfying $\tilde\mu<0<\tilde\lambda$ and $0<H<1$. Time reversal preserves the crossing region and the visible--visible two-fold, while exchanging the sliding and escaping regions. Hence $-\tilde Z\in\CLequi$.

The change of coordinates $(x,y,z)\mapsto(-x,-y,z)$ commutes with $S$, preserves $\Sigma^\pm$ and transforms the reversed normal form into~\eqref{eq:residual_normal_form} with parameters
\[
(\lambda,\mu,H,\kappa)=(-\tilde\lambda,-\tilde\mu,H,-\tilde\kappa).
\]
Since $\lambda<0<\mu$, Proposition~\ref{cor:class} applies, and there is a unique symmetric crossing periodic orbit of simple period if and only if $H\in(H_{\mathrm g},H_\infty)$, with both endpoints evaluated at $(\lambda,\mu)$.

For $(\lambda,\mu)\in\mathcal R$, the reversal of stability yields a subcritical Neimark--Sacker bifurcation as $H$ decreases through $H_D$. For $H\in(H_D,H_D^+)$, the attracting periodic orbit is surrounded by a symmetric repelling topological torus that attracts nearby backward trajectories other than the periodic orbit itself. The torus meets $\Sigma$ only in the crossing region, and its flight annuli meet with a corner along an open arc of each intersection curve for every $\tilde\kappa\in\R$.
\end{remark}

\subsection{Construction and numerical illustration}\label{subsec:numerics}
The construction for $Z_0$ starts with the critical flight time. It then uses the return on $\Sigma$ to approximate the invariant curve before following the flights in space. The distinction between rational and irrational rotation numbers matters here because a single trajectory need not sample the whole torus.

\begin{enumerate}
\item[(i)] \emph{Bifurcation parameters.} Fix $\mu>0$ and $\lambda\in(-\mu,0)$. Compute $t_D$ by Newton's method applied to $\log\det N=0$, starting at the upper bound in~\eqref{eq:tDbounds}, and obtain $H_D$ from~\eqref{eq:HDcosh}. Continue if $(\lambda,\mu)\in\mathcal R$, as determined by~\eqref{eq:trace} at $t_D$. This holds automatically for $0<\mu<\mu_0$.

\item[(ii)] \emph{Periodic orbit.} Choose $H$ sufficiently close to $H_D$ from above, within the interval of Theorem~\ref{thm:main}, and compute the half-period $t=\eta^{-1}(H)\in(\pi,t_D)$. The crossing point is $p^*=(x_0(t),y_0(t),0)$, and the bifurcation parameter of the normal form is $\beta=\sqrt{\det N}-1>0$, where $\det N=e^{(\lambda+2\mu)t}y_0(t)/x_0(t)$.

\item[(iii)] \emph{Invariant curve.} Iterate the reduced map $F$, given by~\eqref{eq:F}, from initial points in $U_H\setminus\{p^*\}$. The distance of the iterates to $\mathcal K_H$ tends to zero. For irrational rotation number, each orbit on the curve is dense. For rational rotation number, a single orbit may sample only a finite subset in the limit. In that case the graph transform in Lemma~\ref{lem:normal} approximates the entire curve. At each iteration, the flight time $\tau_X(y)$ is determined by $y_0(\tau_X(y))=y$. In the normalization of Proposition~\ref{prop:sign}, the leading-order approximation of the normal-form radius is $|\zeta|\approx\sqrt{\beta/|\ell_1|}$.

\item[(iv)] \emph{Invariant torus.} For each $a=(x,y,0)\in\mathcal K_H$, construct the $X$-flight parametrized by $\vartheta\in[0,\tau_X(y)]$ through
\[
\begin{gathered}
z(\vartheta)=\zeta_\mu\bigl(1-e^{\mu\vartheta}(\cos\vartheta-\mu\sin\vartheta)\bigr)+y\,e^{\mu\vartheta}\sin\vartheta,\qquad
y(\vartheta)=z'(\vartheta),\\
x(\vartheta)=Hy(\vartheta)-H(2\mu-\lambda)z(\vartheta)+e^{\lambda\vartheta}(x-Hy).
\end{gathered}
\]
The union of these flights and their $S$-images gives $\T_H$.
\end{enumerate}

Consider $(\lambda,\mu)=(-1/4,1/2)\in\mathcal R_0$. Starting from $t_1=\pi+\arctan(2)\approx4.2487$, Newton's method in step~(i) yields $t_D\approx3.991300$. Equation~\eqref{eq:HDcosh} gives $H_D=\cosh(t_D/4)/\cosh(t_D/2)\approx0.411196$, while~\eqref{eq:trace} gives $\tr N\approx0.768$. Equation~\eqref{eq:meanflight} gives $m\approx1.109808$. Hence~\eqref{eq:lyapsign} yields $\ell_1\approx-1.016$ in the normalization of Proposition~\ref{prop:sign} and $-0.1216$ for a unit eigenvector. As $H\downarrow H_D$, the rotation number of $F|_{\mathcal K_H}$ in the orientation given by $\arg\zeta$ tends to $\theta_0/(2\pi)\approx0.18726$.

\begin{figure}[H]
    \centering
    \begin{subfigure}[H]{0.4\textwidth}
        \centering
        \includegraphics[width=\linewidth]{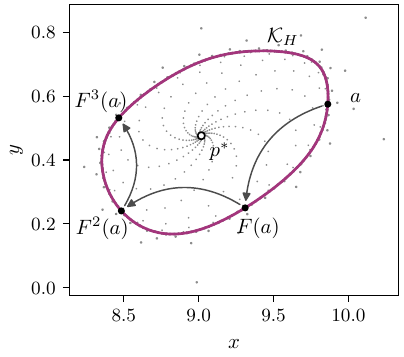}
        \caption{}
        \label{fig:curve_a}
    \end{subfigure}
    \hfill
    \begin{subfigure}[H]{0.4\textwidth}
        \centering
        \includegraphics[width=\linewidth]{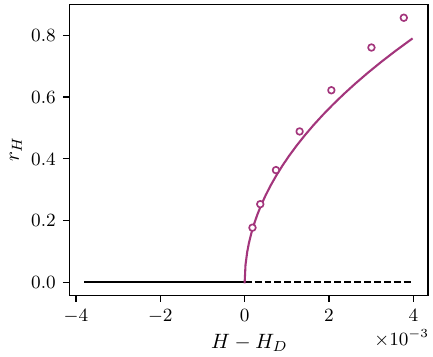}
        \caption{}
        \label{fig:curve_b}
    \end{subfigure}
    \caption{Numerical illustration of the Neimark--Sacker
    bifurcation at $(\lambda,\mu)=(-1/4,1/2)$.
    (a) Invariant curve of the reduced map for
    $H-H_D\approx3.8\times10^{-3}$.
    (b) The horizontal line represents the fixed point, attracting for $H<H_D$ (solid) and repelling for $H>H_D$ (dashed) near the bifurcation. For $H>H_D$ the circles give the sampled maximal distance $r_H$ from the curve to $p^*$ and the colored line gives the
    normal-form prediction.}
    \label{fig:curve}
\end{figure}

For steps~(ii)--(iv), take $\beta=0.020$, giving $H-H_D\approx3.8\times10^{-3}$ and a repelling cycle through $p^*\approx(9.0174,0.4762,0)$. Figure~\ref{fig:curve}\subref{fig:curve_a} shows iterates of $F$ approaching $\mathcal K_H$ from both sides, with a clockwise rotation of about $0.186$ turns per iterate in the $(x,y)$-plane. With $q_F=(-g'(y_0),e^{i\theta_0})^{\mathsf T}$ and $\ell_1$ normalized as in Proposition~\ref{prop:sign} at $H_D$, the linear part $\zeta q_F+\bar\zeta\bar q_F$ of the inverse normal-form change reverses the $\arg\zeta$ orientation of Proposition~\ref{cor:torus_dynamics}, since $\det[\,\operatorname{Re}q_F,-\operatorname{Im}q_F\,]=g'(y_0)\sin\theta_0<0$. It yields the leading-order prediction
\[
r_H=\max_{a\in\mathcal K_H}\|a-p^*\|=2\sqrt{\frac{\beta}{|\ell_1|}}\,\bigl\|[\,\operatorname{Re} q_F,\,-\operatorname{Im} q_F\,]\bigr\|_2+o(\sqrt\beta)
\]
in the Euclidean operator norm, compared with sampled values in Figure~\ref{fig:curve}\subref{fig:curve_b}.

\begin{figure}[H]
\centering
\includegraphics[width=0.58\textwidth,trim=20pt 24pt 0pt 38pt,clip]{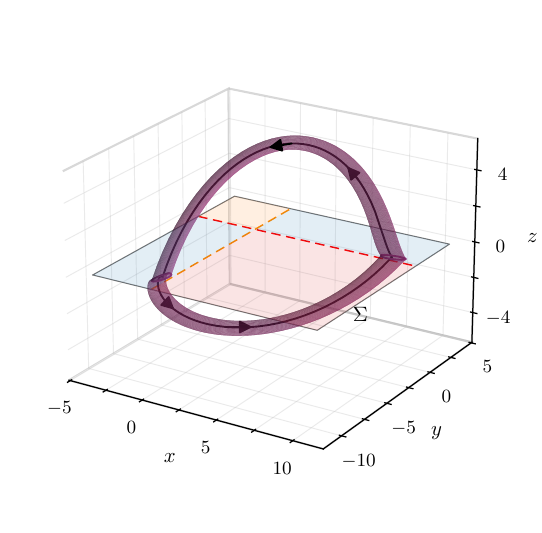}
\caption{Numerical illustration of the torus, drawn using the $X$-flights from the curve sampled in Figure~\ref{fig:curve}\subref{fig:curve_a} and their $S$-images below $\Sigma$, with the computed repelling cycle inside (black). Arrows indicate the direction of time. On $\Sigma$, blue marks the crossing regions, red the attracting sliding region and orange the escaping region.}
\label{fig:torus}
\end{figure}

The sampled flights and their symmetric images are shown in Figure~\ref{fig:torus}.

\FloatBarrier
\section{Concluding remarks}\label{sec:conclusion}

The existence of attracting invariant tori in autonomous three-dimensional piecewise-affine systems can be understood here as part of the bifurcation diagram of an analytically characterized branch of periodic orbits. The results complement the perturbative theory of torus bifurcations for near-identity maps~\cite{CandidoNovaesRivera2026} by establishing the transition from periodic to toroidal dynamics through an explicit variation of the geometry of the vector fields, with their eigenvalues fixed. The connection with the almost-global attraction of crossing cycles established in~\cite{FerreiraGlobal2026} places these different dynamical regimes within the same equivariant class.

The construction also clarifies the relation between the smooth dynamics of a return map and the regularity of invariant sets in a Filippov system. Even when the crossing return is smooth and admits a smooth attracting invariant curve, the corresponding torus can be only piecewise smooth. Thus the classical mechanism of Neimark--Sacker bifurcation extends naturally to invariant surfaces whose geometry reflects the discontinuity of the vector field.

The global continuation of the crossing tori and the possibility of a flip bifurcation of the symmetric cycle remain questions of interest for the class studied here.

\section*{Funding}
No funding was received to assist with the preparation of this manuscript.

\section*{Competing interests}
The author declares no competing financial interests or personal relationships that could have appeared to influence the work reported in this paper.

\section*{Declaration on the use of generative AI}
During the development of this work, Claude Opus (Anthropic) and Codex (OpenAI) were used to assist with mathematical exploration and manuscript revision. The author is responsible for independently verifying the mathematical arguments, computations and proofs and assumes full responsibility for the accuracy, interpretation and presentation of the manuscript.

\bibliographystyle{elsarticle-num-names}
\bibliography{torus_neimark_sacker}

\begin{thebibliography}{25}
\expandafter\ifx\csname natexlab\endcsname\relax\def\natexlab#1{#1}\fi
\providecommand{\url}[1]{\texttt{#1}}
\providecommand{\href}[2]{#2}
\providecommand{\path}[1]{#1}
\providecommand{\DOIprefix}{doi:}
\providecommand{\ArXivprefix}{arXiv:}
\providecommand{\URLprefix}{URL: }
\providecommand{\Pubmedprefix}{pmid:}
\providecommand{\doi}[1]{\href{http://dx.doi.org/#1}{\path{#1}}}
\providecommand{\Pubmed}[1]{\href{pmid:#1}{\path{#1}}}
\providecommand{\bibinfo}[2]{#2}
\ifx\xfnm\relax \def\xfnm[#1]{\unskip,\space#1}\fi
\bibitem[{Filippov(1988)}]{Filippov1988}
\bibinfo{author}{A.~F. Filippov}, \bibinfo{title}{Differential Equations with
  Discontinuous Righthand Sides}, volume~\bibinfo{volume}{18} of
  \textit{\bibinfo{series}{Mathematics and Its Applications (Soviet Series)}},
  \bibinfo{publisher}{Kluwer Academic Publishers},
  \bibinfo{address}{Dordrecht}, \bibinfo{year}{1988}.
  \DOIprefix\doi{10.1007/978-94-015-7793-9}, \bibinfo{note}{edited by F. M.
  Arscott}.
\bibitem[{di~Bernardo et~al.(2008)di~Bernardo, Budd, Champneys, and
  Kowalczyk}]{diBernardo2008}
\bibinfo{author}{M.~di~Bernardo}, \bibinfo{author}{C.~J. Budd},
  \bibinfo{author}{A.~R. Champneys}, \bibinfo{author}{P.~Kowalczyk},
  \bibinfo{title}{Piecewise-smooth Dynamical Systems: Theory and Applications},
  volume \bibinfo{volume}{163} of \textit{\bibinfo{series}{Applied Mathematical
  Sciences}}, \bibinfo{publisher}{Springer}, \bibinfo{address}{London},
  \bibinfo{year}{2008}. \DOIprefix\doi{10.1007/978-1-84628-708-4}.
\bibitem[{Brogliato(2016)}]{Brogliato}
\bibinfo{author}{B.~Brogliato}, \bibinfo{title}{Nonsmooth Mechanics: Models,
  Dynamics and Control}, Communications and Control Engineering,
  \bibinfo{edition}{3rd} ed., \bibinfo{publisher}{Springer},
  \bibinfo{address}{Cham}, \bibinfo{year}{2016}.
  \DOIprefix\doi{10.1007/978-3-319-28664-8}.
\bibitem[{Belykh et~al.(2023)Belykh, Kuske, Porfiri, and Simpson}]{belykh}
\bibinfo{author}{I.~Belykh}, \bibinfo{author}{R.~Kuske},
  \bibinfo{author}{M.~Porfiri}, \bibinfo{author}{D.~J.~W. Simpson},
\newblock \bibinfo{title}{Beyond the {B}ristol book: Advances and perspectives
  in non-smooth dynamics and applications},
\newblock \bibinfo{journal}{Chaos} \bibinfo{volume}{33} (\bibinfo{year}{2023})
  \bibinfo{pages}{010402}. \DOIprefix\doi{10.1063/5.0138169}.
\bibitem[{Coombes et~al.(2024)Coombes, \c{S}ayli, Thul, Nicks, Porter, and
  Lai}]{coombes2023}
\bibinfo{author}{S.~Coombes}, \bibinfo{author}{M.~\c{S}ayli},
  \bibinfo{author}{R.~Thul}, \bibinfo{author}{R.~Nicks}, \bibinfo{author}{M.~A.
  Porter}, \bibinfo{author}{Y.~M. Lai},
\newblock \bibinfo{title}{Oscillatory networks: Insights from piecewise-linear
  modeling},
\newblock \bibinfo{journal}{SIAM Rev.} \bibinfo{volume}{66}
  (\bibinfo{year}{2024}) \bibinfo{pages}{619--679}.
  \DOIprefix\doi{10.1137/22M1534365}.
\bibitem[{Makarenkov and Lamb(2012)}]{MakarenkovLamb2012}
\bibinfo{author}{O.~Makarenkov}, \bibinfo{author}{J.~S.~W. Lamb},
\newblock \bibinfo{title}{Dynamics and bifurcations of nonsmooth systems: A
  survey},
\newblock \bibinfo{journal}{Physica D} \bibinfo{volume}{241}
  (\bibinfo{year}{2012}) \bibinfo{pages}{1826--1844}.
  \DOIprefix\doi{10.1016/j.physd.2012.08.002}.
\bibitem[{Colombo and Jeffrey(2013)}]{ColomboJeffrey2013}
\bibinfo{author}{A.~Colombo}, \bibinfo{author}{M.~R. Jeffrey},
\newblock \bibinfo{title}{The two-fold singularity of nonsmooth flows: Leading
  order dynamics in {$n$}-dimensions},
\newblock \bibinfo{journal}{Physica D} \bibinfo{volume}{263}
  (\bibinfo{year}{2013}) \bibinfo{pages}{1--10}.
  \DOIprefix\doi{10.1016/j.physd.2013.07.015}.
\bibitem[{Colombo and Jeffrey(2011)}]{ColomboJeffrey2011}
\bibinfo{author}{A.~Colombo}, \bibinfo{author}{M.~R. Jeffrey},
\newblock \bibinfo{title}{Nondeterministic chaos, and the two-fold singularity
  in piecewise smooth flows},
\newblock \bibinfo{journal}{SIAM J. Appl. Dyn. Syst.} \bibinfo{volume}{10}
  (\bibinfo{year}{2011}) \bibinfo{pages}{423--451}.
  \DOIprefix\doi{10.1137/100801846}.
\bibitem[{Jeffrey and Colombo(2009)}]{JeffreyColombo2009}
\bibinfo{author}{M.~R. Jeffrey}, \bibinfo{author}{A.~Colombo},
\newblock \bibinfo{title}{The two-fold singularity of discontinuous vector
  fields},
\newblock \bibinfo{journal}{SIAM J. Appl. Dyn. Syst.} \bibinfo{volume}{8}
  (\bibinfo{year}{2009}) \bibinfo{pages}{624--640}.
  \DOIprefix\doi{10.1137/08073113X}.
\bibitem[{Teixeira(1990)}]{Teixeira1990}
\bibinfo{author}{M.~A. Teixeira},
\newblock \bibinfo{title}{Stability conditions for discontinuous vector
  fields},
\newblock \bibinfo{journal}{J. Differ. Equ.} \bibinfo{volume}{88}
  (\bibinfo{year}{1990}) \bibinfo{pages}{15--29}.
  \DOIprefix\doi{10.1016/0022-0396(90)90106-Y}.
\bibitem[{Ferreira et~al.(2026)Ferreira, Freitas, and
  Medrado}]{FerreiraFreitasMedrado2026}
\bibinfo{author}{S.~C.~S. Ferreira}, \bibinfo{author}{B.~R. Freitas},
  \bibinfo{author}{J.~C.~R. Medrado},
\newblock \bibinfo{title}{Limit cycles of {3D} piecewise linear systems with
  concurrent tangent lines},
\newblock \bibinfo{journal}{Nonlinear Anal., Real World Appl.}
  \bibinfo{volume}{91} (\bibinfo{year}{2026}) \bibinfo{pages}{104587}.
  \DOIprefix\doi{10.1016/j.nonrwa.2025.104587}.
\bibitem[{Kuznetsov(2023)}]{Kuznetsov2023}
\bibinfo{author}{Y.~A. Kuznetsov}, \bibinfo{title}{Elements of Applied
  Bifurcation Theory}, volume \bibinfo{volume}{112} of
  \textit{\bibinfo{series}{Applied Mathematical Sciences}},
  \bibinfo{edition}{4th} ed., \bibinfo{publisher}{Springer},
  \bibinfo{address}{Cham}, \bibinfo{year}{2023}.
  \DOIprefix\doi{10.1007/978-3-031-22007-4}.
\bibitem[{di~Bernardo et~al.(2002)di~Bernardo, Kowalczyk, and
  Nordmark}]{diBernardoKowalczykNordmark2002}
\bibinfo{author}{M.~di~Bernardo}, \bibinfo{author}{P.~Kowalczyk},
  \bibinfo{author}{A.~Nordmark},
\newblock \bibinfo{title}{Bifurcations of dynamical systems with sliding:
  derivation of normal-form mappings},
\newblock \bibinfo{journal}{Physica D} \bibinfo{volume}{170}
  (\bibinfo{year}{2002}) \bibinfo{pages}{175--205}.
  \DOIprefix\doi{10.1016/S0167-2789(02)00547-X}.
\bibitem[{Glendinning et~al.(2012)Glendinning, Kowalczyk, and
  Nordmark}]{GlendinningKowalczykNordmark2012}
\bibinfo{author}{P.~Glendinning}, \bibinfo{author}{P.~Kowalczyk},
  \bibinfo{author}{A.~B. Nordmark},
\newblock \bibinfo{title}{Attractors near grazing--sliding bifurcations},
\newblock \bibinfo{journal}{Nonlinearity} \bibinfo{volume}{25}
  (\bibinfo{year}{2012}) \bibinfo{pages}{1867--1885}.
  \DOIprefix\doi{10.1088/0951-7715/25/6/1867}.
\bibitem[{Jeffrey and Hogan(2011)}]{JeffreyHogan2011}
\bibinfo{author}{M.~R. Jeffrey}, \bibinfo{author}{S.~J. Hogan},
\newblock \bibinfo{title}{The geometry of generic sliding bifurcations},
\newblock \bibinfo{journal}{SIAM Rev.} \bibinfo{volume}{53}
  (\bibinfo{year}{2011}) \bibinfo{pages}{505--525}.
  \DOIprefix\doi{10.1137/090764608}.
\bibitem[{Novaes et~al.(2017)Novaes, Ponce, and
  Var{\~a}o}]{NovaesPonceVarao2017}
\bibinfo{author}{D.~D. Novaes}, \bibinfo{author}{G.~Ponce},
  \bibinfo{author}{R.~Var{\~a}o},
\newblock \bibinfo{title}{Chaos induced by sliding phenomena in {F}ilippov
  systems},
\newblock \bibinfo{journal}{J. Dyn. Differ. Equ.} \bibinfo{volume}{29}
  (\bibinfo{year}{2017}) \bibinfo{pages}{1569--1583}.
  \DOIprefix\doi{10.1007/s10884-017-9580-8}.
\bibitem[{Szalai and Osinga(2008)}]{SzalaiOsinga2008}
\bibinfo{author}{R.~Szalai}, \bibinfo{author}{H.~M. Osinga},
\newblock \bibinfo{title}{Invariant polygons in systems with grazing--sliding},
\newblock \bibinfo{journal}{Chaos} \bibinfo{volume}{18} (\bibinfo{year}{2008})
  \bibinfo{pages}{023121}. \DOIprefix\doi{10.1063/1.2904774}.
\bibitem[{Szalai and Osinga(2009)}]{SzalaiOsinga2009}
\bibinfo{author}{R.~Szalai}, \bibinfo{author}{H.~M. Osinga},
\newblock \bibinfo{title}{{A}rnol'd tongues arising from a grazing--sliding
  bifurcation},
\newblock \bibinfo{journal}{SIAM J. Appl. Dyn. Syst.} \bibinfo{volume}{8}
  (\bibinfo{year}{2009}) \bibinfo{pages}{1434--1461}.
  \DOIprefix\doi{10.1137/09076235X}.
\bibitem[{Castillo(2020)}]{Castillo2020}
\bibinfo{author}{J.~Castillo},
\newblock \bibinfo{title}{The pseudo-{H}opf bifurcation and derived attractors
  in {3D} {F}ilippov linear systems with a {T}eixeira singularity},
\newblock \bibinfo{journal}{Chaos} \bibinfo{volume}{30} (\bibinfo{year}{2020})
  \bibinfo{pages}{113101}. \DOIprefix\doi{10.1063/5.0014830}.
\bibitem[{Gomide and Teixeira(2022)}]{GomideTeixeira2022}
\bibinfo{author}{O.~M.~L. Gomide}, \bibinfo{author}{M.~A. Teixeira},
\newblock \bibinfo{title}{Chains in {3D} {F}ilippov systems: A chaotic
  phenomenon},
\newblock \bibinfo{journal}{J. Math. Pures Appl.} \bibinfo{volume}{159}
  (\bibinfo{year}{2022}) \bibinfo{pages}{168--195}.
  \DOIprefix\doi{10.1016/j.matpur.2021.12.002}.
\bibitem[{Zhang et~al.(2021)Zhang, Zeng, Li, Xie, and
  Grebogi}]{ZhangZengLiXieGrebogi2021}
\bibinfo{author}{X.~Zhang}, \bibinfo{author}{C.~Zeng}, \bibinfo{author}{D.~Li},
  \bibinfo{author}{J.~Xie}, \bibinfo{author}{C.~Grebogi},
\newblock \bibinfo{title}{Invariant torus and its destruction for an oscillator
  with dry friction},
\newblock \bibinfo{journal}{Nonlinear Dyn.} \bibinfo{volume}{104}
  (\bibinfo{year}{2021}) \bibinfo{pages}{3467--3477}.
  \DOIprefix\doi{10.1007/s11071-021-06492-2}.
\bibitem[{C{\^a}ndido et~al.(2026)C{\^a}ndido, Novaes, and
  Rivera}]{CandidoNovaesRivera2026}
\bibinfo{author}{M.~R. C{\^a}ndido}, \bibinfo{author}{D.~D. Novaes},
  \bibinfo{author}{J.~S.~G. Rivera},
\newblock \bibinfo{title}{Limit tori in non-smooth systems: an analytic
  detection method and an existence result for piecewise linear systems},
\newblock \bibinfo{journal}{J. Nonlinear Sci.} \bibinfo{volume}{36}
  (\bibinfo{year}{2026}) \bibinfo{pages}{116}.
  \DOIprefix\doi{10.1007/s00332-026-10328-x}.
\bibitem[{Ferreira(2026)}]{FerreiraGlobal2026}
\bibinfo{author}{S.~C.~S. Ferreira}, \bibinfo{title}{A {Lyapunov} approach to
  almost-global attraction of limit cycles in {3D} {Filippov} oscillators with
  a visible--visible two-fold}, \bibinfo{year}{2026}.
  \bibinfo{note}{\href{https://arxiv.org/abs/2609.33034}{arXiv:2609.33034}}.
\bibitem[{Novaes and Pereira(2026)}]{NovaesPereira2025}
\bibinfo{author}{D.~D. Novaes}, \bibinfo{author}{P.~C. C.~R. Pereira},
\newblock \bibinfo{title}{Normal hyperbolicity in secondary {H}opf
  bifurcations},
\newblock \bibinfo{journal}{Mat. Contemp.}  (\bibinfo{year}{2026}).
  \DOIprefix\doi{10.1007/s44425-026-00039-6}, \bibinfo{note}{online first}.
\bibitem[{Brin and Stuck(2002)}]{BrinStuck2002}
\bibinfo{author}{M.~Brin}, \bibinfo{author}{G.~Stuck},
  \bibinfo{title}{Introduction to Dynamical Systems},
  \bibinfo{publisher}{Cambridge University Press},
  \bibinfo{address}{Cambridge}, \bibinfo{year}{2002}.
  \DOIprefix\doi{10.1017/CBO9780511755316}.

\end{thebibliography}

\end{document}